\documentclass[11pt,a4paper]{article}
\usepackage[T1]{fontenc}
\usepackage{lmodern}
\usepackage[utf8]{inputenc}
\usepackage{amsmath,amssymb,amsthm,mathtools,mathrsfs}
\usepackage[margin=26mm]{geometry}
\usepackage{microtype,enumitem}
\usepackage{xcolor}
\usepackage[colorlinks=true,linkcolor=blue!40!black,citecolor=blue!40!black,urlcolor=blue!40!black]{hyperref}
\hypersetup{
  pdftitle={Entropy formulas for Schr\"odinger bridges on Riemannian manifolds and under Ricci flow},
  pdfauthor={Yu-Zhao Wang and Xiang-Dong Li}
}
\numberwithin{equation}{section}
\allowdisplaybreaks[2]
\newtheorem{theorem}{Theorem}[section]
\newtheorem{proposition}[theorem]{Proposition}
\newtheorem{lemma}[theorem]{Lemma}
\newtheorem{corollary}[theorem]{Corollary}
\theoremstyle{definition}
\newtheorem{definition}[theorem]{Definition}
\theoremstyle{remark}
\newtheorem{remark}[theorem]{Remark}
\newtheorem{example}[theorem]{Example}
\newcommand{\Ric}{\operatorname{Ric}}
\newcommand{\Hess}{\nabla^2}
\newcommand{\diver}{\operatorname{div}}
\newcommand{\Vol}{\operatorname{Vol}}
\newcommand{\tr}{\operatorname{tr}}

\newcommand{\cA}{\mathcal A}
\newcommand{\cC}{\mathcal C}
\newcommand{\cF}{\mathcal F}
\newcommand{\cW}{\mathcal W}
\newcommand{\cN}{\mathcal N}
\newcommand{\dd}{\,d}
\newcommand{\dV}{\,dV}
\newcommand{\vel}{\mathbf v}
\title{\bfseries Entropy formulas for Schr\"odinger bridges on Riemannian manifolds and  Ricci flow}
\author{Yu-Zhao Wang\footnote{Y.-Z. Wang was supported by the Fundamental Research Program of Shanxi Province (Grant No. 202303021211001).} \qquad Xiang-Dong Li\thanks{
Research of X.-D. Li has been supported by National Key R\&D Program of China (No. 2020YF0712700),  NSFC No. 12571159,  12171458,  11771430 and Key Laboratory RCSDS, CAS, No. 2008DP173182.
}}
\date{}
\begin{document}
\maketitle

\begin{abstract}
We study Schr\"odinger bridges on fixed Riemannian manifolds and a Fisher regularization of the $L_0$ transport action under Ricci flow. On a closed manifold with nonnegative Ricci curvature, the geodesic-scale $W$-entropy is strictly decreasing, and Fisher information gives a quantitative bound on the second derivative of the entropy power. Under Ricci flow, we prove an $\mathcal F_\varepsilon$-monotonicity formula without a curvature sign assumption and characterize equality. A shrinking normalization gives Perelman's $W$-entropy on the conjugate heat branch. In both settings, fixing one bridge potential yields a logarithmic Sobolev inequality with a monotone variational constant.

\end{abstract}



\section{Introduction}\label{sec-intro}

Perelman's $\mathcal F$- and $W$-entropies relate Ricci flow to steady and shrinking solitons \cite{Perelman}. Ni established the corresponding $W$-formula for the heat equation on a fixed manifold \cite{Ni}; see also \cite{LiWitten,LiLiPower} for weighted heat equations and entropy power. These results motivate the study of entropy along Schr\"odinger bridges, whose density and velocity evolve together.

The Benamou--Brenier formula \cite{BB} and Otto calculus \cite{Otto} express quadratic transport through a density and a velocity satisfying the continuity equation. Entropy convexity along Wasserstein geodesics is closely tied to Ricci curvature \cite{McCann,LV,Sturm}. The Schr\"odinger problem minimizes relative entropy with respect to a reference path measure among laws with prescribed endpoint marginals \cite{Leonard}. For a Brownian reference, the symmetric dynamical action includes both kinetic energy and Fisher information \cite{GLR,GT}. The Fisher term gives the acceleration of an entropic interpolation \cite{Conforti}. Entropy convexity and estimates for the usual Shannon entropy power along entropic interpolations have been studied in \cite{LeonardConvex,Ripani,Tamanini}.

Li and Li proved a $W$-formula for Wasserstein geodesics and developed Langevin deformations on Wasserstein space \cite{LiLiSurvey,LiLi}. As in their Fisher-information example, the static bridge equations form a Langevin system without friction. The potential energy is $-\varepsilon^2 I/8$, where $\varepsilon$ is the noise parameter and $I$ is Fisher information. We use the geodesic time normalization. The corresponding entropy power $e^{-H/n}$ is the square root of Shannon's entropy power $e^{-2H/n}$. The first main result gives an exact $W$-derivative in this normalization and a bound for the second derivative of $e^{-H/n}$ in terms of Fisher information.

For Ricci flow, Topping studied $\mathcal L$-optimal transport \cite{Topping}, and McCann and Topping proved transport contraction for conjugate heat flows \cite{MT}. Lott derived an entropy convexity identity for the $L_0$ action \cite{Lott}. Li and Li used damping and Boltzmann entropy to interpolate between the conjugate heat equation and Lott's $L_0$ equations \cite{LiLiRF}. We instead add Fisher information and a scalar-curvature term to the $L_0$ action. The latter term gives a curvature weight in the reference path measure and leads to a second Ricci--Hessian square in the entropy derivative. At zero noise, our $\mathcal F_0$ agrees with the $W$-functional of \cite[Section~4.2]{LiLiRF}.

Throughout, $(M,g)$ is a closed, connected $n$-dimensional Riemannian manifold, $n\ge1$, except in the explicit Euclidean example. We work with smooth solutions and positive densities of unit mass. On an evolving manifold, $\dV$ is the volume form of the metric at the indicated time. We write $\Delta=\diver\nabla$ and use the metric inner product $\langle\cdot,\cdot\rangle$ and tensor contraction $A:B$. Set
\[
h:=\log\rho,\qquad
H:=\int_M\rho\log\rho\dV,\qquad
I:=\int_M|\nabla h|^2\rho\dV.
\]
The parameter $\varepsilon\ge0$ is fixed, and primes denote derivatives in forward time $t$.

\begin{theorem}[Static $W$-entropy and entropy power]\label{thm-intro-static}
Let $g$ be fixed and suppose that $(\rho,\phi)$ satisfies
\begin{equation}\label{static-system}
\begin{cases}
\partial_t\rho+\diver(\rho\nabla\phi)=0,\\[2pt]
\partial_t\phi+\dfrac12|\nabla\phi|^2
=-\dfrac{\varepsilon^2}{4}
\left(\Delta h+\dfrac12|\nabla h|^2\right).
\end{cases}
\end{equation}
For $t>0$, define
\[
H_n(t):=-H-\frac n2\log(4\pi e t^2),\qquad
\cW(t):=(tH_n)',\qquad
\cN(t):=e^{-H/n}.
\]
Then
\begin{align}
\cW'(t)
={}&-t\int_M\left[
\left|\Hess\phi-\frac gt\right|^2+
\Ric(\nabla\phi,\nabla\phi)\right]\rho\dV\notag\\
&-\frac{\varepsilon^2t}{4}\int_M
\left[|\Hess h|^2+\Ric(\nabla h,\nabla h)\right]\rho\dV,
\label{intro-static-W}\\
\frac{n\cN''(t)}{\cN(t)}
={}&\frac1n\left(H'+\frac nt\right)^2+\frac{\cW'(t)}{t}.
\label{intro-static-NIW}
\end{align}
If $\Ric\ge0$, then $\cW'(t)<0$ and
\begin{equation}\label{intro-static-bound}
\cN''(t)\le-\frac{\varepsilon^2}{4n^2}\cN(t) I(t)^2\le0 .
\end{equation}
The equality conditions for the entropy power are given in Corollary~\ref{cor-static-rigidity}.
\end{theorem}

\begin{remark}[Zero noise and the heat equation]
At $\varepsilon=0$, \eqref{static-system} is the Wasserstein geodesic system, and \eqref{intro-static-W} reduces to the geodesic formula of Li and Li \cite{LiLi}.
At $\varepsilon=2$, the choice $\phi=-h$ gives the heat equation. In that case Ni's entropy is $\cW_{\mathrm{Ni}}=\cW+\tfrac n2(\log t+1)$; see Corollary~\ref{cor-static-heat}.
\end{remark}

\begin{theorem}[$\mathcal F_\varepsilon$-monotonicity for $L_0$]\label{thm-intro-RF}
Let $\partial_tg=-2\Ric$ and suppose that $(\rho,\phi)$ satisfies
\begin{equation}\label{intro-RF-cont}
\begin{cases}
\partial_t\rho+\diver(\rho\nabla\phi)=R\rho,\\[3pt]
\partial_t\phi+\dfrac12|\nabla\phi|^2-\dfrac12R
=-\dfrac{\varepsilon^2}{4}
\left(\Delta h+\dfrac12|\nabla h|^2-\dfrac12R\right).
\end{cases}
\end{equation}
Define
\begin{equation}\label{intro-F-definition}
\cF_\varepsilon(\rho,\phi)
:=-\int_M\left(\Delta\phi+\frac12|\nabla\phi|^2-\frac12R\right)\rho\dV
+\frac{\varepsilon^2}{8}\int_M(|\nabla h|^2+R)\rho\dV.
\end{equation}
Then, for every $\varepsilon\ge0$,
\begin{equation}\label{intro-F-monotonicity}
\cF_\varepsilon'
=\int_M|\Ric-\Hess\phi|^2\rho\dV
+\frac{\varepsilon^2}{4}\int_M|\Ric-\Hess h|^2\rho\dV\ge0 .
\end{equation}
No curvature sign assumption is required. Theorem~\ref{thm-Fepsilon} gives equivalent formulas for $\cF_\varepsilon$, and Corollary~\ref{cor-F-rigidity} characterizes equality.
\end{theorem}

\begin{remark}[The Lott and Perelman special cases]
At $\varepsilon=0$, $\cF_0=(H-P)'$, with $P=\int_M\phi\rho\dV$, and \eqref{intro-F-monotonicity} is Lott's second-variation formula \cite{Lott}.
At $\varepsilon=2$, the bridge system admits the conjugate heat branch $\phi=h$. On this branch, \eqref{intro-F-monotonicity} is Perelman's $\mathcal F$-formula \cite{Perelman}; see Corollary~\ref{cor-L0-Fheat}. Setting $\varepsilon=2$ alone does not impose $\phi=h$.
\end{remark}

Section~\ref{sec-static-BB} treats the fixed metric. Section~\ref{sec-RF-variation} treats the $L_0$ action under Ricci flow and gives a shrinking $W$-normalization. In each setting we obtain a log-Sobolev inequality by minimizing at a fixed time with one bridge potential prescribed. A separate infimum, over bridges defined on a common interval, gives entropy bounds in Sections~\ref{subsec-static-inequalities} and~\ref{subsec-L0-inequalities}.

We leave the Fisher regularizations of Lott's $L_-$ and $L_+$ actions \cite{Lott} for future work. In particular, we plan to study their relation to Perelman's shrinking entropy and the expanding entropy of Feldman, Ilmanen, and Ni \cite{Perelman,FIN}.

\section{\texorpdfstring{Static variation and $W$-entropy}{Static variation and W-entropy}}\label{sec-static-BB}\label{sec-static-W}

\subsection{The dynamical Benamou--Brenier formula and variation}

Fix a metric $g$, a time interval $[t_0,t_1]$, and endpoint probability measures $\rho_i\dV$, $i=0,1$.
A controlled diffusion with drift $\mathbf b$ satisfies
\begin{equation}\label{static-FP}
\partial_t\rho+\diver(\rho\mathbf b)=\frac\varepsilon2\Delta\rho.
\end{equation}
Define its current velocity by
\begin{equation}\label{static-current}
\vel=\mathbf b-\frac\varepsilon2\nabla h.
\end{equation}
Since $\nabla\rho=\rho\nabla h$, equation \eqref{static-FP} is equivalent to
\begin{equation}\label{static-cont}
\partial_t\rho+\diver(\rho\vel)=0.
\end{equation}
Along this continuity equation,
\begin{equation}\label{static-Hfirst-v}
H'=\int_M(1+h)\partial_t\rho\dV
=\int_M{\langle \nabla h,\vel\rangle}\rho\dV.
\end{equation}
Expanding the square gives
\begin{align}
\frac12\int_{t_0}^{t_1}\int_M|\mathbf b|^2\rho\dV\dd t
={}&\frac12\int_{t_0}^{t_1}\int_M
\left(|\vel|^2+\frac{\varepsilon^2}{4}|\nabla h|^2\right)\rho\dV\dd t
+\frac\varepsilon2\bigl(H(t_1)-H(t_0)\bigr).
\label{static-drift-current}
\end{align}
The last term depends only on the endpoints. For $\varepsilon>0$, Girsanov's formula identifies the drift energy, divided by $\varepsilon$, with the relative entropy of the controlled diffusion with respect to Brownian motion of generator $(\varepsilon/2)\Delta$, up to a fixed initial-marginal term; see \cite{Leonard,GT}. The symmetric dynamical cost is therefore
\begin{equation}\label{static-BB}
\begin{aligned}
\cC_\varepsilon(\rho_0,\rho_1)
=\inf_{\rho,\vel}
\frac12\int_{t_0}^{t_1}\int_M
\left(|\vel|^2+\frac{\varepsilon^2}{4}|\nabla\log\rho|^2\right)
\rho\dV\dd t.
\end{aligned}
\end{equation}
The infimum is taken under \eqref{static-cont} with the prescribed endpoints. In the weak formulation, the Fisher information is $4\int_M|\nabla\sqrt\rho|^2\dV$, and the Fisher term is omitted at $\varepsilon=0$. The first-variation calculation below is for smooth positive densities. With the metric fixed and the curvature term removed, the multiplier argument in Section~\ref{sec-RF-variation} gives $\vel=\nabla\phi$ and \eqref{static-system}.

\begin{lemma}[Two integration-by-parts identities]\label{lem-static-IBP}
For every smooth function $p$,
\begin{align}
\int_M\Delta\left(\Delta h+\frac12|\nabla h|^2\right)\rho\dV
&=\int_M\left(|\Hess h|^2+\Ric(\nabla h,\nabla h)\right)\rho\dV,
\label{IBP-pure}\\
-\int_M\left\langle \nabla\left(\Delta h+\frac12|\nabla h|^2\right),\nabla p\right\rangle\rho\dV
&=\int_M\left(\Hess h:\Hess p+
\Ric(\nabla h,\nabla p)\right)\rho\dV.
\label{IBP-mixed}
\end{align}
\end{lemma}
\begin{proof}
Bochner's formula gives
\begin{align*}
\Delta\left(\Delta h+\frac12|\nabla h|^2\right)
=|\Hess h|^2+\Ric(\nabla h,\nabla h)+\Delta\Delta h+{\langle \nabla h,\nabla\Delta h\rangle}.
\end{align*}
The last two terms have zero integral against $\rho\dV$.
This proves \eqref{IBP-pure}.
For the second identity, use $\nabla^i h_{ij}=\nabla_j\Delta h+R_{jk}h_k$ to obtain
\begin{align*}
\int_M\Hess h:\Hess p\,\rho\dV
&=-\int_M\left[{\langle \nabla\Delta h,\nabla p\rangle}
+\Ric(\nabla h,\nabla p)
+\Hess h(\nabla h,\nabla p)\right]\rho\dV.
\end{align*}
Since $\Hess h(\nabla h,\nabla p)=\tfrac12\langle \nabla|\nabla h|^2,\nabla p\rangle$, identity \eqref{IBP-mixed} follows.
\end{proof}

\begin{proposition}[Static entropy variation]\label{prop-static-entropy}
Along \eqref{static-system},
\begin{align}
H'&=\int_M\langle \nabla h,\nabla\phi\rangle\rho\dV
=-\int_M\Delta\phi\,\rho\dV,
\label{static-Hprime}\\
H''&=\int_M\left(|\Hess\phi|^2+\Ric(\nabla\phi,\nabla\phi)\right)\rho\dV
+\frac{\varepsilon^2}{4}\int_M
\left(|\Hess h|^2+\Ric(\nabla h,\nabla h)\right)\rho\dV,
\label{static-Hsecond}\\
I'&=2\int_M\left(\Hess\phi:\Hess h+
\Ric(\nabla\phi,\nabla h)\right)\rho\dV.
\label{static-Iprime}
\end{align}
\end{proposition}
\begin{proof}
For any smooth time-dependent function $p$, the continuity equation implies
\begin{equation}\label{static-material}
\frac d{dt}\int_Mp\rho\dV
=\int_M\left(\partial_tp+\langle \nabla p,\nabla\phi\rangle\right)\rho\dV.
\end{equation}
Taking $p=h$, or using \eqref{static-Hfirst-v} directly, gives \eqref{static-Hprime}.
Differentiating its last term, we get
\begin{align*}
H''
&=-\int_M\left(\Delta\partial_t\phi+
\langle \nabla\Delta\phi,\nabla\phi\rangle\right)\rho\dV\\
&=\int_M\left(\frac12\Delta|\nabla\phi|^2-
\langle \nabla\Delta\phi,\nabla\phi\rangle\right)\rho\dV
+\frac{\varepsilon^2}{4}\int_M
\Delta\left(\Delta h+\frac12|\nabla h|^2\right)\rho\dV.
\end{align*}
The Hamilton--Jacobi equation gives the second equality.
Apply Bochner's formula to the first term and \eqref{IBP-pure} to the last integral to obtain \eqref{static-Hsecond}.

To differentiate the Fisher information, use
\[
\diver(\rho\nabla h)
=\rho\Delta h+\langle\nabla\rho,\nabla h\rangle
=\rho\bigl(\Delta h+|\nabla h|^2\bigr).
\]
The metric is fixed, so differentiation and integration by parts give
\begin{align*}
I'
&=\int_M |\nabla h|^2\rho_t\dV
  +2\int_M \langle\nabla h,\nabla h_t\rangle\rho\dV\\
&=\int_M |\nabla h|^2\rho_t\dV
  -2\int_M h_t\,\diver(\rho\nabla h)\dV\\
&=\int_M |\nabla h|^2\rho_t\dV
  -2\int_M \bigl(\Delta h+|\nabla h|^2\bigr)\rho_t\dV\\
&=-2\int_M \left(\Delta h+\frac12|\nabla h|^2\right)
  \rho_t\dV.
\end{align*}
Substituting the continuity equation
$\rho_t=-\diver(\rho\nabla\phi)$ and integrating by parts once more,
we obtain
\begin{align*}
I'=-2\int_M
  \left\langle
    \nabla\left(\Delta h+\frac12|\nabla h|^2\right),
    \nabla\phi
  \right\rangle\rho\dV.
\end{align*}
Applying \eqref{IBP-mixed} with $p=\phi$ now yields
\[
I'
=2\int_M\left(
  \Hess\phi:\Hess h+\Ric(\nabla\phi,\nabla h)
\right)\rho\dV,
\]
which proves \eqref{static-Iprime}.
\end{proof}

\subsection{W-entropy and entropy power}

Consider the Euclidean model density
\[
G_{n,t}(x)=(4\pi t^2)^{-n/2}\exp\left(-\frac{|x|^2}{4t^2}\right),
\qquad t>0.
\]
Its value of $H$ is $H(G_{n,t})=-\tfrac n2\log(4\pi e t^2)$.
Define the entropy difference
\begin{equation}\label{static-Hn}
H_n=H(G_{n,t})-H(\rho)
=-H-\frac n2\log(4\pi e t^2).
\end{equation}
Set
\begin{equation}\label{static-f}
f=-h-\frac n2\log(4\pi e t^2),
\qquad
\rho=(4\pi e t^2)^{-n/2}e^{-f}.
\end{equation}
Then $H_n=\int_Mf\rho\dV$ and $\nabla f=-\nabla h$.

\begin{theorem}[{The static $W$-entropy formula}]\label{prop-static-Wforms}
The following expressions agree:
\begin{align}
\cW(t)&=\frac d{dt}(tH_n),\label{static-Wentropy}\\
\cW(t)&=\int_M\left[t\,\langle \nabla f,\nabla\phi\rangle+f-n\right]\rho\dV
=\int_M(t\Delta\phi+f-n)\rho\dV.
\label{static-Wintegral}
\end{align}
We have
\begin{align}
\frac d{dt}\cW(t)={}&-t\int_M\left[
\left|\Hess\phi-\frac gt\right|^2+
\Ric(\nabla\phi,\nabla\phi)\right]\rho\dV\notag\\
&-\frac{\varepsilon^2t}{4}\int_M
\left[|\Hess f|^2+\Ric(\nabla f,\nabla f)\right]\rho\dV.
\label{Static-W}
\end{align}
\end{theorem}

\begin{proof}

By \eqref{static-Hn}, we have
\[
H_n'=-H'-\frac nt,
\qquad
H_n''=-H''+\frac n{t^2}.
\]
Since $H_n=\int_M f\rho\dV$ and $\int_M\rho\dV=1$,
the definition \eqref{static-Wentropy} gives
\[
\cW(t)=H_n+tH_n'
=\int_M(f-n)\rho\dV-tH'.
\]
By \eqref{static-Hprime} and $\nabla f=-\nabla h$,
\[
-H'=\int_M\langle\nabla f,\nabla\phi\rangle\rho\dV
=\int_M\Delta\phi\,\rho\dV.
\]
Substituting these two expressions for $-H'$ gives
\eqref{static-Wintegral}.

Differentiating $\cW=H_n+tH_n'$ yields
\begin{align*}
\cW'
=2H_n'+tH_n''
=-tH''-2H'-\frac nt.
\end{align*}
Expanding the square, we have
\begin{align*}
-t\int_M\left|\Hess\phi-\frac gt\right|^2\rho\dV
&=-t\int_M|\Hess\phi|^2\rho\dV
  +2\int_M\Delta\phi\,\rho\dV-\frac nt\\
&=-t\int_M|\Hess\phi|^2\rho\dV-2H'-\frac nt.
\end{align*}
Finally, substitute \eqref{static-Hsecond} into
$\cW'=-tH''-2H'-n/t$ and apply the preceding square identity.
The definition \eqref{static-f} gives
$\Hess f=-\Hess h$ and $\nabla f=-\nabla h$, since $f+h$ depends only on $t$.
Thus
\begin{align*}
\cW'
=-t\int_M
\left[
\left|\Hess\phi-\frac gt\right|^2
+\Ric(\nabla\phi,\nabla\phi)
\right]\rho\dV-\frac{\varepsilon^2t}{4}\int_M
\left[
|\Hess f|^2+\Ric(\nabla f,\nabla f)
\right]\rho\dV,
\end{align*}
which is \eqref{Static-W}.
\end{proof}

\begin{theorem}[Static entropy power]\label{thm-static-power}
Let $\cN=e^{-H/n}$. Then
\begin{align}
\frac{n\cN''}{\cN}
={}&-\int_M\left[
\left|\Hess\phi+\frac{H'}n g\right|^2
+\Ric(\nabla\phi,\nabla\phi)\right]\rho\dV\notag\\
&-\frac{\varepsilon^2}{4}\int_M
\left[|\Hess h|^2+\Ric(\nabla h,\nabla h)\right]\rho\dV.
\label{static-power-square}
\end{align}
If $\Ric\ge0$, then
\begin{align}
H''&\ge\frac{(H')^2}{n}+\frac{\varepsilon^2}{4n}I^2,
\label{static-dimensional-H}\\
-\frac{\cW'}t&\ge\frac1n\left(H'+\frac nt\right)^2
+\frac{\varepsilon^2}{4n}I^2,
\label{static-dimensional-W}\\
\cN''&\le-\frac{\varepsilon^2}{4n^2}\cN I^2.
\label{static-dimensional-N}
\end{align}
\end{theorem}
\begin{proof}
Direct differentiation gives
\[
\frac{n\cN''}{\cN}=\frac{(H')^2}{n}-H''.
\]
Since $\int_M\Delta\phi\,\rho\dV=-H'$,
\[
\int_M\left|\Hess\phi+\frac{H'}ng\right|^2\rho\dV
=\int_M|\Hess\phi|^2\rho\dV-\frac{(H')^2}{n}.
\]
Combining this with \eqref{static-Hsecond} proves \eqref{static-power-square}.
Combining the identity for $\cN''$ with $\cW'=-tH''-2H'-n/t$ gives \eqref{intro-static-NIW}.
Finally, the trace bound for symmetric tensors and Cauchy--Schwarz under a probability measure give
\[
\int_M|\Hess\phi|^2\rho\dV\ge\frac{(H')^2}{n},
\qquad
\int_M|\Hess h|^2\rho\dV\ge
\frac1n\left(\int_M\Delta h\rho\dV\right)^2=\frac{I^2}{n}.
\]
This proves \eqref{static-dimensional-H}; the other two estimates follow.
\end{proof}

\begin{corollary}[Equality on a closed manifold]\label{cor-static-rigidity}
Suppose $\Ric\ge0$ and $t>0$. Then $\cW'(t)<0$. Equality in \eqref{static-dimensional-N} at a given time holds precisely when $\phi$ is spatially constant and, if $\varepsilon>0$, $\rho=\Vol_g(M)^{-1}$. For $\varepsilon=0$ there is no further restriction on $\rho$ at that time. These conditions are also equivalent to $\cN''=0$. If equality holds throughout an interval, then $\rho$ and $\phi$ are independent of time there.
\end{corollary}
\begin{proof}
If $\cW'=0$, then \eqref{Static-W} and positivity of $\rho$ give $\Hess\phi=g/t$. Taking the trace and integrating against $\dV$ gives $0=n\Vol_g(M)/t$, a contradiction.

For the entropy-power bound, equality requires the spatial constancy of the traces in the Cauchy--Schwarz inequalities used to prove \eqref{static-dimensional-H}. In fact, the tensor equalities are $\Hess\phi=-(H'/n)g$ and, when $\varepsilon>0$, $\Hess h=-(I/n)g$. Taking the traces and integrating against $\dV$ gives $H'=0$ and, in the second case, $I=0$. Thus $\phi$ is harmonic and hence constant; when $I=0$, the mass condition gives $\rho=\Vol_g(M)^{-1}$. Conversely, these conditions make all contributing squares vanish. If they hold throughout an interval, both time derivatives vanish by \eqref{static-system}.
\end{proof}

\subsection{Zero noise and the heat branch}

\begin{corollary}[{The zero-noise formula of Li and Li \cite{LiLi}}]\label{cor-static-zero}
At $\varepsilon=0$, in the usual weak continuity-equation formulation, \eqref{static-BB} is the classical Benamou--Brenier formula:
\[
{\cC_0}(\rho_0,\rho_1)
=\frac{W_{2,g}^2(\rho_0\dV,\rho_1\dV)}{2(t_1-t_0)}.
\]
For a smooth geodesic solution, the entropy and $W$ derivatives are
\[
H''(t)=\int_M\left(|\Hess\phi|^2+\Ric(\nabla\phi,\nabla\phi)\right)\rho\dV,
\]
\[
\cW'(t)=-t\int_M\left[
\left|\Hess\phi-\frac gt\right|^2+\Ric(\nabla\phi,\nabla\phi)
\right]\rho\dV.
\]
\end{corollary}
These formulas follow by setting $\varepsilon=0$ in the static action and entropy identities.

\begin{corollary}[$\varepsilon=2$ and Ni's formula]\label{cor-static-heat}
Let $\varepsilon=2$ and $\phi=-h$. Then the bridge system reduces to $\partial_t\rho=\Delta\rho$, and
\[
H'=-I,\qquad
H''=-I'=2\int_M\left(|\Hess h|^2+\Ric(\nabla h,\nabla h)\right)\rho\dV.
\]
With the heat time scale, set
\[
H_n^{\mathrm{heat}}=-H-\frac n2\log(4\pi e t),
\qquad
f_{\mathrm{heat}}=-h-\frac n2\log(4\pi t).
\]
Then
\begin{align}
\cW_{\mathrm{Ni}}
&=(tH_n^{\mathrm{heat}})'
=\int_M\left(t|\nabla f_{\mathrm{heat}}|^2+f_{\mathrm{heat}}-n\right)\rho\dV,
\label{Ni-definition}\\
\cW_{\mathrm{Ni}}'
&=-2t\int_M\left[
\left|\Hess f_{\mathrm{heat}}-\frac g{2t}\right|^2
+\Ric(\nabla f_{\mathrm{heat}},\nabla f_{\mathrm{heat}})
\right]\rho\dV.
\label{Ni-formula}
\end{align}
The geodesic-scale functional used above is related to Ni's functional by
\begin{equation}\label{Ni-static-relation}
\cW_{\mathrm{Ni}}=\cW+\frac n2\log t+\frac n2.
\end{equation}
The heat-scale entropy power is $\cN^2=e^{-2H/n}$, and the entropy-power identity in this normalization is
\begin{equation}\label{NIW}
\frac{n(\cN^2)''}{2\cN^2}
=\frac{\cW_{\mathrm{Ni}}'}{t}
+\frac2n\left(H'+\frac n{2t}\right)^2 .
\end{equation}
\end{corollary}
\begin{proof}
The continuity equation with $\phi=-h$ is the heat equation; the second bridge equation gives the same equation.
Proposition~\ref{prop-static-entropy} supplies $H',H''$ and $I'$.
Differentiate $tH_n^{\mathrm{heat}}$ and use $H'=-I$ to obtain \eqref{Ni-definition}.
A further differentiation gives
\[
\cW_{\mathrm{Ni}}'=2I-\frac n{2t}
-2t\int_M\left(|\Hess h|^2+\Ric(\nabla h,\nabla h)\right)\rho\dV.
\]
Since $\int_M\Delta f_{\mathrm{heat}}\rho\dV=I$, completing the square gives \eqref{Ni-formula}.
Comparing the two entropy differences proves \eqref{Ni-static-relation}. Combining $\cW_{\mathrm{Ni}}'=-tH''-2H'-n/(2t)$ with $n(\cN^2)''/(2\cN^2)=2(H')^2/n-H''$ gives \eqref{NIW}, the heat-entropy-power identity of Li and Li \cite{LiLiPower}.
\end{proof}

\subsection{A log-Sobolev inequality and an entropy bound}\label{subsec-static-inequalities}

For the log-Sobolev inequality we vary the density at a fixed time while keeping $\phi+\varepsilon h/2$ from a reference bridge. The entropy bound uses a different infimum, taken over solutions on a common time interval.

\begin{proposition}[The static variational constant and log-Sobolev inequality]\label{prop-static-log-sobolev}
Let $\varepsilon>0$ and fix a smooth solution $(\rho,\phi)$ of \eqref{static-system} on $[t_0,t_1]$. At a time $t>0$ in this interval, set $u=\sqrt{\widetilde\rho}$ for the trial density, so $u>0$ and $\int_M u^2\dV=1$. Define
\begin{equation}\label{static-mu-bridge}
\mu_\varepsilon^{\mathrm{stat}}(t)
:=\inf_{\substack{u\in C^\infty(M),\ u>0\\ \int_M u^2\dV=1}}
\cW(t;u^2,\widetilde\phi),
\qquad
\widetilde\phi=\phi+\frac{\varepsilon}{2}\bigl(h-\log u^2\bigr).
\end{equation}
We evaluate $\cW(t;u^2,\widetilde\phi)$ by the integral in \eqref{static-Wintegral}. The trial pair is specified at time $t$. In terms of $u$ this gives
\begin{align}
\cW(t;u^2,\widetilde\phi)
={}&2\varepsilon t\int_M|\nabla u|^2\dV
-\int_M u^2\log u^2\dV
+t\int_M\Delta\left(\phi+\frac{\varepsilon}{2}h\right)u^2\dV
\notag\\
&-\frac n2\log(4\pi e t^2)-n.
\label{static-W-u-bridge}
\end{align}
The infimum is attained by a smooth positive function $u$ satisfying
\begin{align}
-2\varepsilon t\Delta u-u\log u^2
+t\Delta\left(\phi+\frac{\varepsilon}{2}h\right)u
&=\left[\mu_\varepsilon^{\mathrm{stat}}(t)+\frac n2\log(4\pi e t^2)+n\right]u.
\label{static-EL-bridge}
\end{align}
The corresponding log-Sobolev inequality is
\begin{align}
\int_M u^2\log u^2\dV\le{}&
2\varepsilon t\int_M|\nabla u|^2\dV
+t\int_M\Delta\left(\phi+\frac{\varepsilon}{2}h\right)u^2\dV
\notag\\
&-\frac n2\log(4\pi e t^2)-n-\mu_\varepsilon^{\mathrm{stat}}(t)
\label{static-log-sobolev-bridge}
\end{align}
for all $u\in H^1(M)$ with $\int_M u^2\dV=1$, with equality at a minimizer. If $\Ric\ge0$, then $\mu_\varepsilon^{\mathrm{stat}}$ is strictly decreasing on the positive part of the time interval. On the reference bridge, \eqref{static-log-sobolev-bridge} is equivalent to
\begin{equation}\label{static-entropy-upper-bridge}
(tH)'\le-\mu_\varepsilon^{\mathrm{stat}}(t)-\frac n2\log(4\pi e t^2)-n.
\end{equation}
\end{proposition}
\begin{proof}
Substitute $\widetilde\phi$ from \eqref{static-mu-bridge} into \eqref{static-Wintegral}. Since
$-\int_M\Delta\log u^2\,u^2\dV=4\int_M|\nabla u|^2\dV$ for $u>0$, this gives \eqref{static-W-u-bridge}.

To show attainment, first minimize the right-hand side of \eqref{static-W-u-bridge} over the unit sphere in $H^1(M)$, taking $u^2\log u^2=0$ at $u=0$. Choose $r>2$ so that $H^1(M)$ embeds compactly into $L^r(M)$. Jensen's inequality gives
\[
\int_M u^2\log u^2\dV
\le \frac{2}{r-2}\log\int_M|u|^r\dV .
\]
By Sobolev embedding, this upper bound grows at most logarithmically in $1+\int_M|\nabla u|^2\dV$. Since $2\varepsilon t>0$ and the potential is smooth, a minimizing sequence is bounded in $H^1$. The mass, potential and entropy terms converge along a strongly $L^r$ convergent subsequence, and the Dirichlet integral is weakly lower semicontinuous. Thus a minimizer exists, and replacing it by its absolute value gives a nonnegative minimizer.

Differentiate \eqref{static-W-u-bridge} along $(u+s\eta)/\|u+s\eta\|_{L^2}$ with $\int_M u\eta\dV=0$. Dividing the derivative by two gives
\[
0=\int_M\left[
2\varepsilon t\langle\nabla u,\nabla\eta\rangle
+\left(t\Delta\left(\phi+\frac{\varepsilon}{2}h\right)-\log u^2-1\right)u\eta
\right]\dV .
\]
Integration by parts gives the Euler--Lagrange equation. The term $-u$ is absorbed into the mass multiplier, and testing the equation against $u$ identifies its coefficient on the right as the minimized value of \eqref{static-W-u-bridge} plus $\frac n2\log(4\pi e t^2)+n$.

For completeness, the weak equation implies $u\in C^2(M)$ by elliptic bootstrapping, using $|u\log u^2|\le C_\delta(1+|u|^{1+\delta})$ for arbitrarily small $\delta>0$ and the local H\"older continuity of $u\log u^2$ at zero. It also gives $\Delta u\le C u(1-\log u)$ wherever $0\le u\le1$, with the right-hand side interpreted as zero at $u=0$. If the zero set is nonempty, take a point of $\{u>0\}$ close to its boundary and let $r_0$ be the distance from that point to the zero set, below the injectivity radius. In the annulus $r_0/2\le r\le r_0$, where $r$ is distance to the chosen point, compare $u$ with
\[
w=c\left(e^{-k r^2}-e^{-k r_0^2}\right).
\]
Choose $0<c<1$ below the minimum of $u$ on the inner boundary. For sufficiently large $k$, we have $\Delta w\ge Cw(1-\log w)$: after division by $c e^{-k r^2}$ the left-hand side grows quadratically in $k$, and the right-hand side is at most $C(1+|\log c|+k r_0^2+1/e)$. Since $s(1-\log s)$ is strictly increasing on $[0,1]$, a positive interior maximum of $w-u$ is impossible. The nonzero inward derivative of $w$ at the point of contact contradicts $\nabla u=0$ there. Thus $u>0$, and elliptic regularity now gives smoothness. The minimizer is admissible in \eqref{static-mu-bridge}, so its value is $\mu_\varepsilon^{\mathrm{stat}}(t)$ and the equation is exactly \eqref{static-EL-bridge}.

Rearranging \eqref{static-W-u-bridge} and using the minimum proves \eqref{static-log-sobolev-bridge}. The identity $\cW=(tH_n)'$ gives \eqref{static-entropy-upper-bridge}.

The bridge equations give
\[
\left(\partial_t+\frac{\varepsilon}{2}\Delta\right)
\left(\phi+\frac{\varepsilon}{2}h\right)
+\frac12\left|\nabla\left(\phi+\frac{\varepsilon}{2}h\right)\right|^2=0 .
\]
To compare two times, start with a minimizing density at the earlier time and solve
\[
\partial_t\widetilde\rho
+\diver\left(\widetilde\rho\nabla\left(\phi+\frac{\varepsilon}{2}h\right)\right)
=\frac{\varepsilon}{2}\Delta\widetilde\rho
\]
forward. The solution stays smooth, positive and of unit mass. Setting $\widetilde\phi=\phi+\frac{\varepsilon}{2}(h-\log\widetilde\rho)$ recovers \eqref{static-system}. If $\Ric\ge0$, Corollary~\ref{cor-static-rigidity} gives strict decrease of $\cW$ along the resulting solution. The minimum at the later time is at most the value of $\cW$ on this competitor, so $\mu_\varepsilon^{\mathrm{stat}}$ strictly decreases.
\end{proof}

At $\varepsilon=2$ and $\phi=-h$, the potential term in \eqref{static-log-sobolev-bridge} vanishes. In the heat normalization the corresponding infimum is $\mu_2^{\mathrm{stat}}(t)+\frac n2(\log t+1)$ by \eqref{Ni-static-relation}; it yields the log-Sobolev inequality associated with Ni's entropy \cite{Ni}.

\begin{proposition}[An entropy bound on a fixed interval]\label{prop-static-alpha-bridge}
Suppose $\Ric\ge0$ and let $\varepsilon\ge0$. Fix $[t_0,t_1]$ and allow the two endpoint densities to vary. Define
\begin{equation}\label{static-alpha-bridge}
\alpha_\varepsilon^{\mathrm{stat}}(t)
=\inf\left\{
H'(t)-\frac12\int_M\left(|\nabla\phi|^2-\frac{\varepsilon^2}{4}|\nabla h|^2\right)\rho\dV
\right\},
\end{equation}
where the infimum is over smooth positive solutions of \eqref{static-system} on the whole interval. Then $\alpha_\varepsilon^{\mathrm{stat}}$ is finite and nondecreasing on $(t_0,t_1]$. Every bridge in this class satisfies
\begin{equation}\label{static-entropy-lower-bridge}
H'(t)\ge\alpha_\varepsilon^{\mathrm{stat}}(t)
+\frac12\int_M\left(|\nabla\phi|^2-\frac{\varepsilon^2}{4}|\nabla h|^2\right)\rho\dV .
\end{equation}
\end{proposition}
\begin{proof}
By \eqref{static-material}, the derivative of $\frac12\int_M|\nabla\phi|^2\rho\dV$ is
\[
\int_M\left\langle\nabla\left(\phi_t+\frac12|\nabla\phi|^2\right),
\nabla\phi\right\rangle\rho\dV=\frac{\varepsilon^2}{8}I',
\]
where the equality follows from \eqref{static-system}, \eqref{IBP-mixed}, and \eqref{static-Iprime}. Hence the derivative of the expression in braces in \eqref{static-alpha-bridge} is $H''\ge0$ by \eqref{static-Hsecond}. The infimum is over the same class at every time, so it is nondecreasing.

For $\varepsilon>0$, the expression in braces equals $\int_M(\phi_t-\Delta\phi)\rho\dV$, by \eqref{static-system} and \eqref{static-Hprime}. Since $\int_M h_t\rho\dV=0$, it can be written as
\[
\frac{\varepsilon}{2}I
+\int_M(\partial_t-\Delta)\left(\phi-\frac{\varepsilon}{2}h\right)\rho\dV.
\]
The bridge equations show that $e^{-(\phi-\varepsilon h/2)/\varepsilon}$ solves the forward heat equation with diffusivity $\varepsilon/2$. Normalize this positive function to have integral one at $t_0$. The normalization changes $\phi-\varepsilon h/2$ only by a constant. For each $t>t_0$, the positive minimum of the heat kernel gives a uniform lower bound for the normalized function. Upper bounds for the kernel and its first two spatial derivatives give the corresponding upper bounds for the function and its derivatives. The heat equation then also bounds its time derivative. Thus the last integral is bounded below independently of the bridge.

When $\varepsilon=0$, the characteristics of $\nabla\phi$ are constant-speed geodesics that minimize the kinetic action between their endpoints on $[t_0,t]$. Indeed, the Hamilton--Jacobi equation gives, along any comparison path, $\frac{d}{ds}\phi(s,\gamma(s))=\frac12|\dot\gamma|^2-\frac12|\dot\gamma-\nabla\phi|^2$. Comparing with a constant-speed minimizing geodesic bounds $|\nabla\phi(t)|$ by $\operatorname{diam}(M,g)/(t-t_0)$. Moreover, \eqref{static-dimensional-H} gives $H''\ge (H')^2/n$, so
\[
\frac d{dt}\bigl[(t-t_0)^2H'\bigr]\ge -n.
\]
Integrating yields $H'\ge -n/(t-t_0)$. Together these bounds give a finite lower bound for \eqref{static-alpha-bridge}. Finally, \eqref{static-entropy-lower-bridge} is the defining inequality for the infimum.
\end{proof}

The conservation used in the proof simplifies the integrated bound. For $t_0<s<t\le t_1$,
\begin{align}
H(t)-H(s)\ge{}&\int_s^t\alpha_\varepsilon^{\mathrm{stat}}(r)\dd r\notag\\
&+\frac{t-s}{2}\int_M
\left(|\nabla\phi(s)|^2-\frac{\varepsilon^2}{4}|\nabla h(s)|^2\right)\rho(s)\dV.
\label{static-entropy-increment-bridge}
\end{align}

\section{\texorpdfstring{$L_0$-variation and $\mathcal F_\varepsilon$-monotonicity}{L0: variation and F-monotonicity}}\label{sec-RF-variation}

\subsection{The continuity equation and the dynamical action}

Let $g(t)$ be a smooth solution of $\partial_tg=-2\Ric$ on $[t_0,t_1]$.
All spatial derivatives, norms, and volume forms in this section refer to $g(t)$.
Since $\partial_t dV=-R\,dV$, the mass-preserving continuity equation is
\begin{equation}\label{RF-cont-v}
\partial_t\rho+\diver(\rho\vel)=R\rho.
\end{equation}
Indeed, integration gives $\tfrac d{dt}\int_M\rho\dV=\int_M(\partial_t\rho-R\rho)\dV=0$.
The corresponding controlled diffusion equation is
\begin{equation}\label{RF-FP}
\partial_t\rho+\diver(\rho\mathbf b)
=\frac\varepsilon2\Delta\rho+R\rho.
\end{equation}
Again, $\vel=\mathbf b-\tfrac\varepsilon2\nabla h$ gives \eqref{RF-cont-v}.

We consider the curvature-corrected symmetric action
\begin{equation}\label{RF-action}
\cA_\varepsilon^{\mathrm{RF}}(\rho,\vel)
:=\frac12\int_{t_0}^{t_1}\int_M
\left[|\vel|^2+R+\frac{\varepsilon^2}{4}
(|\nabla h|^2+R)\right]\rho\dV\dd t.
\end{equation}
We denote the infimum under \eqref{RF-cont-v} with prescribed endpoint probability measures by $\cC_\varepsilon^{\mathrm{RF}}$. At zero noise the action reduces to Lott's $L_0$ action \cite{Lott}.

Differentiation and \eqref{RF-cont-v} give
\begin{align}
H'
&=\int_M(1+h)\partial_t\rho\dV-\int_MRh\rho\dV\notag\\
&=\int_M{\langle \nabla h,\vel\rangle}\rho\dV+\int_MR\rho\dV.
\label{RF-Hfirst-v}
\end{align}
Combining \eqref{RF-Hfirst-v} and expanding the drift energy gives
\begin{align}
\frac12\int_{t_0}^{t_1}\int_M|\mathbf b|^2\rho\dV\dd t
={}&\frac12\int_{t_0}^{t_1}\int_M
\left(|\vel|^2+\frac{\varepsilon^2}{4}|\nabla h|^2\right)\rho\dV\dd t\notag\\
&+\frac\varepsilon2\bigl(H(t_1)-H(t_0)\bigr)
-\frac\varepsilon2\int_{t_0}^{t_1}\int_MR\rho\dV\dd t.
\label{RF-drift-expansion}
\end{align}
Consequently, \eqref{RF-action} equals
\begin{equation}\label{RF-drift-action}
\cA_\varepsilon^{\mathrm{RF}}
=\frac12\int_{t_0}^{t_1}\int_M|\mathbf b|^2\rho\dV\dd t
+\frac{(\varepsilon+2)^2}{8}\int_{t_0}^{t_1}\int_MR\rho\dV\dd t
-\frac\varepsilon2\bigl(H(t_1)-H(t_0)\bigr).
\end{equation}
For $\varepsilon>0$, this drift action identifies the reference measure for the $L_0$ bridge. Let the unweighted reference diffusion have generator $(\varepsilon/2)\Delta_{g(t)}$ and a smooth positive initial density. Weight its path law by
\[
\exp\left[-\frac{(\varepsilon+2)^2}{8\varepsilon}
\int_{t_0}^{t_1}R(t,X_t)\dd t\right]
\]
and normalize to obtain a probability law. By Girsanov's formula \cite{Leonard}, relative entropy with respect to the unweighted law, multiplied by $\varepsilon$, is $\frac12\int_{t_0}^{t_1}\int_M|\mathbf b|^2\rho\dV\dd t$ up to a term determined by the initial marginal. The logarithm of the weight adds the scalar-curvature term in \eqref{RF-drift-action}, up to the reference normalization constant. The remaining difference in \eqref{RF-drift-action} depends only on the endpoint marginals. Thus, for the controlled diffusions considered here, the Schr\"odinger minimization with this reference is the variational problem \eqref{RF-action}.

For the first variation, fix a smooth positive density path. Its velocity of least kinetic energy is the gradient of a spatial potential $\phi$, determined up to a function of time by $\diver(\rho\nabla\phi)=R\rho-\rho_t$. The right-hand side has zero integral, so this is a solvable elliptic equation on the closed manifold. If another velocity satisfies the same constraint, its difference from $\nabla\phi$ has zero weighted divergence and is orthogonal to $\nabla\phi$ in $L^2(\rho\dV)$. To compute the density variation, use $\phi$ as a multiplier and set
\[
\mathcal L
:=\cA_\varepsilon^{\mathrm{RF}}
+\int_{t_0}^{t_1}\int_M
\phi\bigl(\partial_t\rho+\diver(\rho\vel)-R\rho\bigr)\dV\dd t.
\]
We first account for the evolving volume form:
\[
\frac d{dt}\int_M\phi\rho\dV
=\int_M\bigl(\rho\partial_t\phi+\phi\partial_t\rho-R\phi\rho\bigr)\dV.
\]
Hence
\[
\int_{t_0}^{t_1}\int_M\phi\partial_t\rho\dV\dd t
=\left[\int_M\phi\rho\dV\right]_{t_0}^{t_1}
-\int_{t_0}^{t_1}\int_M\rho\partial_t\phi\dV\dd t
+\int_{t_0}^{t_1}\int_MR\phi\rho\dV\dd t.
\]
The last term cancels the constraint term $-R\phi\rho$.
After spatial integration by parts,
\begin{align}
\mathcal L
={}&\left[\int_M\phi\rho\dV\right]_{t_0}^{t_1}\notag\\
&+\int_{t_0}^{t_1}\int_M\Bigg[
\frac12\rho|\vel|^2
+\frac12\left(1+\frac{\varepsilon^2}{4}\right)R\rho
+\frac{\varepsilon^2}{8}\frac{|\nabla\rho|^2}{\rho}
-\rho\partial_t\phi-\rho \langle \vel,\nabla\phi\rangle\Bigg]\dV\dd t.
\label{RF-Lagrangian}
\end{align}
The velocity variation is $\int_{t_0}^{t_1}\int_M\rho\langle \vel-\nabla\phi,\delta\vel\rangle\dV\dd t$, so $\vel=\nabla\phi$. For the density variation, with the metric fixed at the given time and $\eta=\delta\rho$, we have
\[
\begin{aligned}
\delta I[\eta]
&=\int_M\left(2\langle\nabla h,\nabla\eta\rangle-|\nabla h|^2\eta\right)\dV\\
&=-\int_M(2\Delta h+|\nabla h|^2)\eta\dV .
\end{aligned}
\]
For variations of fixed mass and endpoints one may solve the same weighted elliptic equation for the varied velocity. At a critical point the spatial first variation is therefore constant in space at each time. A time-dependent addition to $\phi$ absorbs this constant, giving
\[
0=\frac12|\vel|^2
+\frac12\left(1+\frac{\varepsilon^2}{4}\right)R
-\partial_t\phi-\langle \vel,\nabla\phi\rangle
-\frac{\varepsilon^2}{4}
\left(\Delta h+\frac12|\nabla h|^2\right).
\]
Substituting $\vel=\nabla\phi$ gives
\begin{equation}\label{RF-system}
\begin{cases}
\partial_t\rho+\diver(\rho\nabla\phi)=R\rho,\\[3pt]
\partial_t\phi+\dfrac12|\nabla\phi|^2-\dfrac12R
=-\dfrac{\varepsilon^2}{4}
\left(\Delta h+\dfrac12|\nabla h|^2-\dfrac12R\right).
\end{cases}
\end{equation}

Conversely, a smooth positive solution of \eqref{RF-system} is stationary under the endpoint constraints. The action is convex in $(\rho,\rho\vel)$: the kinetic and Fisher terms are integrals of convex quadratic perspectives, the scalar-curvature term is linear in $\rho$, and the constraint is linear in these variables. Thus the solution minimizes the action among smooth admissible pairs with the same endpoints.

\subsection{Geometric variation formulas}

\begin{lemma}[Basic geometric identities]\label{lem-RF-basic}
Along forward Ricci flow, every smooth time-dependent function $p$ satisfies
\begin{align}
\partial_t dV&=-R\,dV,
\qquad \partial_tR=\Delta R+2|\Ric|^2,
\label{RF-basic-geometry}\\
\partial_t|\nabla p|^2
&=2\Ric(\nabla p,\nabla p)+2\langle \nabla p,\nabla\partial_tp\rangle,
\label{RF-gradient-variation}\\
\partial_t(\Delta p)
&=\Delta(\partial_tp)+2\Ric:\Hess p.
\label{RF-Laplacian-variation}
\end{align}
If $(\rho,\phi)$ satisfies the continuity equation in \eqref{RF-system}, then
\begin{align}
\frac d{dt}\int_Mp\rho\dV
&=\int_M\left(\partial_tp+\langle \nabla p,\nabla\phi\rangle\right)\rho\dV,
\label{RF-material}\\
\partial_th&=R-\Delta\phi-\langle \nabla h,\nabla\phi\rangle.
\label{RF-ht}
\end{align}
At each time, we also have
\begin{equation}\label{RF-Bianchi-integral}
2\int_M\Ric(\nabla h,\nabla p)\rho\dV
=-\int_M\left[\langle \nabla R,\nabla p\rangle+2\Ric:\Hess p\right]\rho\dV.
\end{equation}
\end{lemma}
\begin{proof}
Equations \eqref{RF-basic-geometry}--\eqref{RF-Laplacian-variation} are standard Ricci-flow variation formulas \cite{CLN}.
Differentiating the integral and using the continuity equation, we obtain
\begin{align*}
\frac d{dt}\int_Mp\rho\dV
&=\int_M\left(\rho\partial_tp+p\partial_t\rho-Rp\rho\right)\dV\\
&=\int_M\rho\partial_tp\dV-\int_Mp\diver(\rho\nabla\phi)\dV\\
&=\int_M\left(\partial_tp+\langle\nabla p,\nabla\phi\rangle\right)\rho\dV .
\end{align*}
This proves \eqref{RF-material}. Division of the continuity equation by $\rho$ gives \eqref{RF-ht}.
Finally, the divergence theorem and $\diver\Ric=\tfrac12\,dR$ give
\[
0=\int_M\diver\bigl(\rho\,\Ric(\nabla p,\cdot)\bigr)\dV
=\int_M\left[
\Ric(\nabla h,\nabla p)+\frac12\langle \nabla R,\nabla p\rangle
+\Ric:\Hess p\right]\rho\dV,
\]
which is \eqref{RF-Bianchi-integral}.
\end{proof}

To separate the derivative calculations, we use, in addition to $H$ and $I$,
\begin{equation}\label{RF-auxiliaries}
\begin{gathered}
P:=\int_M\phi\rho\dV,\qquad
K:=\int_M|\nabla\phi|^2\rho\dV,\qquad
S:=\int_MR\rho\dV,\\
Q:=-\int_M\Delta\phi\,\rho\dV,\qquad
\cF:=I+S=\int_M(|\nabla h|^2+R)\rho\dV.
\end{gathered}
\end{equation}
The functional $\cF$ is Perelman's $\mathcal F$-functional evaluated at $\rho$.

\begin{lemma}[{First derivatives for $L_0$ bridges}]\label{lem-RF-derivatives}
Along \eqref{RF-system},
\begin{align}
H'&=Q+S,
\label{RF-Hprime}\\
P'&=\frac12K+\frac12S+\frac{\varepsilon^2}{8}\cF,
\label{RF-Pprime}\\
\frac12K'
&=\int_M\left[\Ric(\nabla\phi,\nabla\phi)
+\frac12\left(1+\frac{\varepsilon^2}{4}\right)
\langle \nabla R,\nabla\phi\rangle\right]\rho\dV\notag\\
&\quad+\frac{\varepsilon^2}{4}\int_M
\left[\Hess\phi:\Hess h+\Ric(\nabla\phi,\nabla h)\right]\rho\dV,
\label{RF-Kprime}\\
S'&=\int_M\left(\Delta R+2|\Ric|^2+\langle \nabla R,\nabla\phi\rangle\right)\rho\dV,
\label{RF-Sprime}\\
Q'&=\int_M\left[|\Hess\phi|^2+\Ric(\nabla\phi,\nabla\phi)
-2\Ric:\Hess\phi
-\frac12\left(1+\frac{\varepsilon^2}{4}\right)\Delta R\right]\rho\dV\notag\\
&\quad+\frac{\varepsilon^2}{4}\int_M
\left[|\Hess h|^2+\Ric(\nabla h,\nabla h)\right]\rho\dV,
\label{RF-Qprime}\\
I'&=2\int_M\left[\Hess\phi:\Hess h+\Ric(\nabla\phi,\nabla h)
+\Ric(\nabla h,\nabla h)+\langle \nabla R,\nabla h\rangle\right]\rho\dV,
\label{RF-Iprime}\\
\cF'&=2\int_M(\Ric-\Hess h):(\Ric-\Hess\phi)\rho\dV.
\label{RF-Fprime}
\end{align}
\end{lemma}
\begin{proof}

\textbf{Step 1: $H'$.}
Equations \eqref{RF-material} and \eqref{RF-ht} give
\[
H'=\int_M\left(h_t+\langle \nabla h,\nabla\phi\rangle\right)\rho\dV
=\int_M(R-\Delta\phi)\rho\dV=Q+S.
\]
The additional term $S$, compared with the static identity $H'=Q$, comes from the evolving volume.

\textbf{Step 2: $P'$.}
Using \eqref{RF-material} and the second equation in \eqref{RF-system}, we have
\begin{align*}
P'
&=\int_M\left(\phi_t+|\nabla\phi|^2\right)\rho\dV\\
&=\frac12K+\frac12\left(1+\frac{\varepsilon^2}{4}\right)S
-\frac{\varepsilon^2}{4}\int_M\left(\Delta h+\frac12|\nabla h|^2\right)\rho\dV.
\end{align*}
Since $\int_M\Delta h\,\rho\dV=-I$, the last integral is $-I/2$.
This gives \eqref{RF-Pprime}.

\textbf{Step 3: $K'$.}
Retain the metric-variation term. By \eqref{RF-gradient-variation} and $p=|\nabla\phi|^2$ in \eqref{RF-material},
\begin{align*}
\frac12K'
&=\int_M\left[\Ric(\nabla\phi,\nabla\phi)
+\langle \nabla\phi,\nabla\phi_t\rangle
+\frac12\langle \nabla|\nabla\phi|^2,\nabla\phi\rangle\right]\rho\dV\\
&=\int_M\left[\Ric(\nabla\phi,\nabla\phi)
+\langle \nabla\phi,\nabla\phi_t\rangle
+\Hess\phi(\nabla\phi,\nabla\phi)\right]\rho\dV.
\end{align*}
To cancel the Hessian term, take the gradient of the Hamilton--Jacobi equation in the form
\[
\nabla\left(\phi_t+\tfrac12|\nabla\phi|^2\right)
=\tfrac12\left(1+\tfrac{\varepsilon^2}{4}\right)\nabla R
-\tfrac{\varepsilon^2}{4}\nabla\left(\Delta h+\tfrac12|\nabla h|^2\right).
\]
Taking the inner product with $\nabla\phi$ gives
\begin{align*}
\frac12K'
={}&\int_M\left[\Ric(\nabla\phi,\nabla\phi)
+\frac12\left(1+\frac{\varepsilon^2}{4}\right)\langle \nabla R,\nabla\phi\rangle\right]\rho\dV\\
&-\frac{\varepsilon^2}{4}\int_M
\left\langle \nabla\left(\Delta h+\frac12|\nabla h|^2\right),\nabla\phi\right\rangle\rho\dV.
\end{align*}
Apply \eqref{IBP-mixed} at the fixed time to obtain \eqref{RF-Kprime}.

\textbf{Step 4: $S'$.}
Set $p=R$ in \eqref{RF-material}:
\[
S'=\int_M\left(R_t+\langle \nabla R,\nabla\phi\rangle\right)\rho\dV
=\int_M\left(\Delta R+2|\Ric|^2+\langle \nabla R,\nabla\phi\rangle\right)\rho\dV.
\]

\textbf{Step 5: $Q'$.}
Apply \eqref{RF-material} to $p=-\Delta\phi$ and use \eqref{RF-Laplacian-variation}:
\begin{align*}
Q'
&=-\int_M\left[\Delta\phi_t+2\Ric:\Hess\phi
+\langle \nabla\Delta\phi,\nabla\phi\rangle\right]\rho\dV\\
&=\int_M\left[\frac12\Delta|\nabla\phi|^2
-\langle \nabla\Delta\phi,\nabla\phi\rangle-2\Ric:\Hess\phi\right]\rho\dV\\
&\quad-\frac12\left(1+\frac{\varepsilon^2}{4}\right)\int_M\Delta R\rho\dV
+\frac{\varepsilon^2}{4}\int_M\Delta\left(\Delta h+\frac12|\nabla h|^2\right)\rho\dV.
\end{align*}
Bochner's formula identifies the Laplacian--gradient combination with
$|\Hess\phi|^2+\Ric(\nabla\phi,\nabla\phi)$.
Identity \eqref{IBP-pure} converts the last integral into a Hessian square and a Ricci term.
This proves \eqref{RF-Qprime}.

\textbf{Step 6: $I'$.}
By \eqref{RF-gradient-variation} and $p=|\nabla h|^2$ in \eqref{RF-material},
\begin{align*}
\frac12I'
&=\int_M\left[\Ric(\nabla h,\nabla h)
+\langle \nabla h,\nabla h_t\rangle
+\Hess h(\nabla h,\nabla\phi)\right]\rho\dV.
\end{align*}
By \eqref{RF-ht},
\[
\langle \nabla h,\nabla h_t\rangle
=\langle \nabla h,\nabla R\rangle-\langle \nabla h,\nabla\Delta\phi\rangle
-\Hess h(\nabla h,\nabla\phi)
-\Hess\phi(\nabla h,\nabla h).
\]
The terms containing $\Hess h(\nabla h,\nabla\phi)$ cancel, so
\begin{align*}
\frac12I'
=\int_M\Big[&\Ric(\nabla h,\nabla h)+\langle \nabla R,\nabla h\rangle-\langle \nabla h,\nabla\Delta\phi\rangle
-\Hess\phi(\nabla h,\nabla h)\Big]\rho\dV.
\end{align*}
Integration by parts uses the divergence of the Hessian:
\begin{align*}
\int_M\Hess\phi:\Hess h\,\rho\dV
&=-\int_M\left[
\left\langle \nabla\Delta\phi,\nabla h\right\rangle
+\Ric(\nabla\phi,\nabla h)+\Hess\phi(\nabla h,\nabla h)
\right]\rho\dV.
\end{align*}
Here $\diver(\Hess\phi)=d\Delta\phi+\Ric(\nabla\phi,\cdot)$ and $\nabla\rho=\rho\nabla h$.

Substitution gives \eqref{RF-Iprime}.
In particular, the geometric correction to $I'$ includes both $\Ric(\nabla h,\nabla h)$ and $\langle \nabla R,\nabla h\rangle$.

\textbf{Step 7: $\cF'$.}
First add $I'$ and $S'$ without completing squares:
\begin{align}
\cF'
=\int_M\Big[&2\Hess\phi:\Hess h
+2\Ric(\nabla\phi,\nabla h)
+2\Ric(\nabla h,\nabla h)\notag\\
&+2\langle \nabla R,\nabla h\rangle+\Delta R
+2|\Ric|^2+\langle \nabla R,\nabla\phi\rangle\Big]\rho\dV.
\label{RF-Fprime-expanded}
\end{align}
Use
\[
\int_M\Delta R\rho\dV=-\int_M\langle \nabla R,\nabla h\rangle\rho\dV.
\]
Then take $p=\phi$ and $p=h$ in \eqref{RF-Bianchi-integral}:
\begin{align*}
\int_M\left[2\Ric(\nabla h,\nabla\phi)+\langle \nabla R,\nabla\phi\rangle\right]\rho\dV
&=-2\int_M\Ric:\Hess\phi\,\rho\dV,\\
\int_M\left[2\Ric(\nabla h,\nabla h)+\langle \nabla R,\nabla h\rangle\right]\rho\dV
&=-2\int_M\Ric:\Hess h\,\rho\dV.
\end{align*}
Substituting these identities in \eqref{RF-Fprime-expanded} leaves
\[
\cF'
=2\int_M\left[|\Ric|^2-\Ric:\Hess\phi-\Ric:\Hess h
+\Hess\phi:\Hess h\right]\rho\dV.
\]
This is \eqref{RF-Fprime}. It explains why adding $S$ cancels all scalar-curvature gradient terms.
\end{proof}

\subsection{\texorpdfstring{Entropy variation and $\mathcal F_\varepsilon$-monotonicity}{Entropy variation and F-monotonicity}}

\begin{proposition}[The second derivative of entropy]\label{prop-RF-Hsecond}
Along \eqref{RF-system},
\begin{align}
H''=\int_M\Big[&|\Hess\phi|^2+\Ric(\nabla\phi,\nabla\phi)
-2\Ric:\Hess\phi+2|\Ric|^2+\langle \nabla R,\nabla\phi\rangle\notag\\
&
+\frac12\left(1-\frac{\varepsilon^2}{4}\right)\Delta R\Big]\rho\dV+\frac{\varepsilon^2}{4}\int_M
\left[|\Hess h|^2+\Ric(\nabla h,\nabla h)\right]\rho\dV.
\label{RF-Hsecond}
\end{align}
\end{proposition}
\begin{proof}
Differentiate $H'=Q+S$ and add \eqref{RF-Qprime} and \eqref{RF-Sprime} term by term.
The coefficient of $\Delta R$ is $1-\tfrac12(1+\varepsilon^2/4)=\tfrac12(1-\varepsilon^2/4)$. The other terms give the stated identity.
\end{proof}

\begin{theorem}[The corrected entropy identity]\label{thm-RF-Lott}
For every fixed $\varepsilon\ge0$,
\begin{align}
(H-P)''
={}&\left(1-\frac{\varepsilon^2}{4}\right)
\int_M|\Ric-\Hess\phi|^2\rho\dV
+\frac{\varepsilon^2}{4}\int_M|\Hess(\phi-h)|^2\rho\dV,
\label{RF-Lott-finite}\\
(H-P)''+\frac{\varepsilon^2}{4}\cF'
={}&\int_M|\Ric-\Hess\phi|^2\rho\dV
+\frac{\varepsilon^2}{4}\int_M|\Ric-\Hess h|^2\rho\dV.
\label{RF-Lott-positive}
\end{align}
Consequently, $H-P$ is convex for $0\le\varepsilon\le2$, while the right-hand side of \eqref{RF-Lott-positive} is nonnegative for every $\varepsilon\ge0$.
\end{theorem}
\begin{proof}
Using $H'=Q+S$ and $P'=\frac12(K+S)+\frac{\varepsilon^2}8\cF$, first write the exact difference:
\begin{equation}\label{RF-Lott-subtraction}
(H-P)''=Q'-\frac12K'+\frac12S'-\frac{\varepsilon^2}{8}\cF'.
\end{equation}
Substitute Lemma~\ref{lem-RF-derivatives}.
The terms independent of $\varepsilon^2/4$ combine as follows:
\begin{align*}
\int_M\Big[&|\Hess\phi|^2+\Ric(\nabla\phi,\nabla\phi)
-2\Ric:\Hess\phi-\tfrac12\Delta R\\
&-\Ric(\nabla\phi,\nabla\phi)-\tfrac12\langle \nabla R,\nabla\phi\rangle
+\tfrac12\Delta R+|\Ric|^2+\tfrac12\langle \nabla R,\nabla\phi\rangle\Big]\rho\dV\\
&=\int_M|\Ric-\Hess\phi|^2\rho\dV.
\end{align*}
The remaining terms proportional to $\varepsilon^2/4$ have coefficient
\begin{align}
\int_M\Big[&-\tfrac12\Delta R+|\Hess h|^2+\Ric(\nabla h,\nabla h)
-\tfrac12\langle \nabla R,\nabla\phi\rangle\notag\\
&-\Hess\phi:\Hess h-\Ric(\nabla\phi,\nabla h)
-(\Ric-\Hess h):(\Ric-\Hess\phi)\Big]\rho\dV.
\label{RF-Lott-noise-coefficient}
\end{align}
The integrated Bianchi identity gives
\begin{align*}
\int_M\Ric(\nabla h,\nabla h)\rho\dV
&=\frac12\int_M\Delta R\rho\dV-\int_M\Ric:\Hess h\,\rho\dV,\\
\int_M\Ric(\nabla h,\nabla\phi)\rho\dV
&=-\frac12\int_M\langle \nabla R,\nabla\phi\rangle\rho\dV
-\int_M\Ric:\Hess\phi\,\rho\dV.
\end{align*}
Thus all $\Delta R$ and $\nabla R$ terms in \eqref{RF-Lott-noise-coefficient} cancel.
Expanding the last tensor product leaves
\begin{align*}
\int_M\Big[&|\Hess h|^2-\Ric:\Hess h-\Hess\phi:\Hess h
+\Ric:\Hess\phi\\
&-|\Ric|^2+\Ric:\Hess\phi+\Ric:\Hess h-\Hess h:\Hess\phi\Big]\rho\dV\\
&=\int_M\left[|\Hess h|^2-2\Hess\phi:\Hess h
+2\Ric:\Hess\phi-|\Ric|^2\right]\rho\dV\\
&=\int_M\left[|\Hess(\phi-h)|^2-|\Ric-\Hess\phi|^2\right]\rho\dV.
\end{align*}
This proves \eqref{RF-Lott-finite}.
Finally, observe that
\[
\Hess(\phi-h)=(\Ric-\Hess h)-(\Ric-\Hess\phi).
\]
Expand its square and add $\varepsilon^2/4$ times \eqref{RF-Fprime}. The cross terms cancel, giving \eqref{RF-Lott-positive}.
\end{proof}

The convexity range in \eqref{RF-Lott-finite} is sharp in dimensions $n\ge2$. On a shrinking positive Einstein flow, choose $\rho=\Vol_{g(t)}(M)^{-1}$ and choose $\phi$ spatially constant with $\phi_t=(1+\varepsilon^2/4)R/2$. These functions solve \eqref{RF-system}. Then $(H-P)''=(1-\varepsilon^2/4)\int_M|\Ric|^2\rho\dV<0$ for $\varepsilon>2$.

\begin{definition}[The $L_0$ bridge functional $\mathcal F_\varepsilon$]\label{def-Fepsilon}
For a smooth positive density and a potential at time $t$, define
\begin{align}
\cF_0(\rho,\phi)
&=-\int_M\left(\Delta\phi+\frac12|\nabla\phi|^2-\frac12R\right)\rho\dV,
\label{Fzero-integral}\\
\cF_\varepsilon(\rho,\phi)
&=\cF_0(\rho,\phi)
+\frac{\varepsilon^2}{8}\int_M(|\nabla h|^2+R)\rho\dV.
\label{Fepsilon-split}
\end{align}
\end{definition}

In \eqref{Fepsilon-split}, $\cF_0$ is the zero-noise formula evaluated on the same pair $(\rho,\phi)$. It can therefore be evaluated on a positive-noise bridge.

\begin{theorem}[Equivalent forms and the two-square formula]\label{thm-Fepsilon}
Along \eqref{RF-system},
\begin{align}
\cF_\varepsilon
&=(H-P)'+\frac{\varepsilon^2}{4}\cF,
\label{Fepsilon-entropy}\\
\cF_\varepsilon
&=\frac12\int_M\left[
\left(1+\frac{\varepsilon^2}{4}\right)(|\nabla h|^2+R)
-|\nabla(\phi-h)|^2\right]\rho\dV,
\label{Fepsilon-square-form}\\
\cF_\varepsilon
&=\int_M(\phi_t-\Delta\phi)\rho\dV.
\label{Fepsilon-heat-operator}
\end{align}
Moreover,
\begin{equation}\label{Fepsilon-monotonicity}
\frac d{dt}\cF_\varepsilon
=\int_M|\Ric-\Hess\phi|^2\rho\dV
+\frac{\varepsilon^2}{4}\int_M|\Ric-\Hess h|^2\rho\dV\ge0.
\end{equation}
The formula holds for every fixed $\varepsilon\ge0$ without a curvature sign assumption.
\end{theorem}
\begin{proof}
Lemma~\ref{lem-RF-derivatives} gives
\[
(H-P)'+\frac{\varepsilon^2}{4}\cF
=Q-\frac K2+\frac S2+\frac{\varepsilon^2}{8}\cF.
\]
This agrees with \eqref{Fzero-integral}--\eqref{Fepsilon-split}.
Integration by parts gives
\[
Q=\int_M\langle \nabla h,\nabla\phi\rangle\rho\dV.
\]
Therefore
\begin{align*}
Q-\frac K2+\frac S2+\frac{\varepsilon^2}{8}\cF
&=\frac12\left[
I+S-(K+I-2Q)\right]+\frac{\varepsilon^2}{8}\cF\\
&=\frac12\int_M\left[
\left(1+\frac{\varepsilon^2}{4}\right)(|\nabla h|^2+R)
-|\nabla(\phi-h)|^2\right]\rho\dV.
\end{align*}
This proves \eqref{Fepsilon-square-form}.

Next use $\int_M\Delta h\,\rho\dV=-I$ to write the second term as
\[
\frac{\varepsilon^2}{8}\cF
=-\frac{\varepsilon^2}{4}\int_M
\left(\Delta h+\frac12|\nabla h|^2-\frac12R\right)\rho\dV.
\]
By the second bridge equation, the right-hand side equals
$\int_M(\phi_t+|\nabla\phi|^2/2-R/2)\rho\dV$.
Substituting in \eqref{Fepsilon-split}, the gradient and curvature terms cancel, proving \eqref{Fepsilon-heat-operator}.
Finally, differentiate \eqref{Fepsilon-entropy} and apply \eqref{RF-Lott-positive} to obtain \eqref{Fepsilon-monotonicity}.
\end{proof}

\begin{corollary}[Steady equality for $\mathcal F_\varepsilon$]\label{cor-F-rigidity}
At a time $t$, equality in \eqref{Fepsilon-monotonicity} holds if and only if $g(t)$ is Ricci flat, $\phi(t,\cdot)$ is constant, and, for $\varepsilon>0$, $\rho(t,\cdot)=\Vol_{g(t)}(M)^{-1}$. At $\varepsilon=0$, $\rho$ may be any smooth positive probability density. If equality holds throughout an interval, the metric, density and potential are all independent of time there.
\end{corollary}
\begin{proof}
The first square gives $\Ric=\Hess\phi$. Its trace is $R=\Delta\phi$. Taking the divergence and using the contracted Bianchi identity yields
\[
\tfrac12\nabla R=\nabla\Delta\phi+\Ric(\nabla\phi,\cdot),
\qquad
\nabla R=-2\Ric(\nabla\phi,\cdot),
\]
where one-forms and vectors are identified by $g$. Taking the divergence again and using $\Hess\phi=\Ric$, we obtain
\[
\Delta R+\langle\nabla\phi,\nabla R\rangle=-2|\Ric|^2.
\]
The integral of the left-hand side against $e^\phi\dV$ vanishes. Hence $\Ric=0$, and $\Delta\phi=0$ implies that $\phi$ is constant. For $\varepsilon>0$, the second square gives $\Hess h=0$, so $h$ is also constant and the stated normalization follows. The converse follows from \eqref{Fepsilon-monotonicity}. If equality holds on an interval, the Ricci flow and \eqref{RF-system} give $g_t=0$, $\rho_t=0$ and $\phi_t=0$ there.
\end{proof}

\begin{remark}[Relation to Ricci-flow Langevin deformation]\label{rem-RF-Langevin}
At each fixed time, variation of curvature-corrected Fisher information in $\rho$ gives
\[
\frac{\delta\cF}{\delta\rho}=-2\Delta h-|\nabla h|^2+R,
\qquad
\mathcal V_t(\rho)=-\frac{\varepsilon^2}{8}\cF(\rho).
\]
Thus the second equation in \eqref{RF-system} reads
$\phi_t+\tfrac12|\nabla\phi|^2-\tfrac12R=-\delta\mathcal V_t/\delta\rho$.
Relative to the $L_0$ geometric term, this is a Langevin equation without friction, with a time-dependent Fisher potential.
Li and Li's deformation \cite[(6.56)--(6.57)]{LiLiRF} uses damping and Boltzmann-entropy forcing. In their monotonicity formula \cite[(6.65)]{LiLiRF}, the additional square involves $\nabla\phi-\nabla h$. In \eqref{Fepsilon-monotonicity}, it involves $\Ric-\Hess h$. Both formulas reduce to Lott's identity, ours at $\varepsilon=0$ and theirs in the formal large-inertia limit.

\end{remark}

\subsection{Zero noise and the conjugate heat equation}

\begin{corollary}[Lott's $L_0$ corrected entropy convexity]\label{cor-L0-Fzero}
At $\varepsilon=0$,
\[
\rho_t+\diver(\rho\nabla\phi)=R\rho,\qquad
\phi_t+\frac12|\nabla\phi|^2=\frac12R,
\]
and
\begin{align}
\cF_0&=(H-P)'
=-\int_M\left(\Delta\phi+\frac12|\nabla\phi|^2-\frac12R\right)\rho\dV,
\label{L0-Fzero}\\
\cF_0'&=(H-P)''
=\int_M|\Ric-\Hess\phi|^2\rho\dV.
\label{L0-Fzero-prime}
\end{align}
This is Lott's forward $L_0$ second-variation formula \cite[Proposition~10 and Corollary~4]{Lott}.
\end{corollary}
These formulas follow by setting $\varepsilon=0$ in \eqref{RF-system} and Theorem~\ref{thm-Fepsilon}.

\begin{corollary}[Perelman's $\mathcal F$-entropy]\label{cor-L0-Fheat}
Let $\varepsilon=2$ and $\phi=h$.
Then the bridge system is equivalent to the conjugate heat equation
\[
\rho_t=-\Delta\rho+R\rho.
\]
In this case,
\begin{align}
\cF_2&=\cF=\int_M(|\nabla h|^2+R)\rho\dV,
\label{L0-Perelman-F}\\
\cF_2'&=2\int_M|\Ric-\Hess h|^2\rho\dV.
\label{L0-Perelman-Fprime}
\end{align}
These are Perelman's $\mathcal F$-entropy and monotonicity formula \cite{Perelman}.
\end{corollary}
\begin{proof}
Substitution of $\phi=h$ in the continuity equation gives the conjugate heat equation and hence $h_t=R-\Delta h-|\nabla h|^2$. Conversely, this identity verifies the Hamilton--Jacobi equation at $\varepsilon=2$ with $\phi=h$.
In \eqref{Fepsilon-square-form}, the velocity correction vanishes and $(1+\varepsilon^2/4)/2=1$.
Hence $\cF_2=\cF$.
The operator representation \eqref{Fepsilon-heat-operator} gives the same conclusion directly:
\[
\cF_2=\int_M(h_t-\Delta h)\rho\dV
=\int_M(R-2\Delta h-|\nabla h|^2)\rho\dV
=\int_M(R+|\nabla h|^2)\rho\dV.
\]
The two tensor squares now agree, yielding \eqref{L0-Perelman-Fprime}.
\end{proof}

\subsection{\texorpdfstring{A shrinking $W$-normalization for $L_0$}{A shrinking W-normalization for L0}}\label{subsec-L0-shrinking-W}

The identity for $\cF_\varepsilon$ also gives a shrinking normalization that recovers Perelman's $W$-entropy on the conjugate-heat equation.
Fix $T>t_1$ and put $\tau=T-t$, so $\tau'=-1$.
All derivatives in this subsection are taken with respect to forward time $t$.
Set
\[
f=-h-\frac n4\left(1+\frac{\varepsilon^2}{4}\right)\log(4\pi\tau).
\]
As before, $\nabla f=-\nabla h$ and $\Hess f=-\Hess h$.
Define
\begin{equation}\label{L0-W-definition}
\cW_\varepsilon^0:
=\tau\cF_\varepsilon-P
-\frac n4\left(1+\frac{\varepsilon^2}{4}\right)
\bigl[\log(4\pi\tau)+2\bigr].
\end{equation}
The superscript $0$ refers to the $L_0$ action. Adding a constant $C$ to $\phi$ shifts $\cW_\varepsilon^0$ by $-C$ and leaves its derivative unchanged.
\begin{corollary}[The shrinking $L_0$ formula]\label{cor-L0-shrinking-W}
For every smooth positive solution of \eqref{RF-system} and every fixed $\varepsilon\ge0$,
\begin{align}
\frac d{dt}\cW_\varepsilon^0
={}&\tau\int_M
\left|\Ric-\Hess\phi-\frac g{2\tau}\right|^2\rho\dV
+\frac{\varepsilon^2\tau}{4}\int_M
\left|\Ric+\Hess f-\frac g{2\tau}\right|^2\rho\dV\ge0.
\label{L0-W-monotonicity}
\end{align}
No curvature sign assumption is needed.
\end{corollary}
\begin{proof}
Equation \eqref{Fepsilon-entropy} gives
$\cF_\varepsilon+P'=H'+\varepsilon^2\cF/4$.
Differentiate \eqref{L0-W-definition}, using $\tau'=-1$:
\[
\frac d{dt}\cW_\varepsilon^0
=\tau\cF_\varepsilon'-H'-\frac{\varepsilon^2}{4}\cF
+\frac n{4\tau}\left(1+\frac{\varepsilon^2}{4}\right).
\]
The two trace integrals are
\[
\int_M\tr(\Ric-\Hess\phi)\rho\dV=H',
\qquad
\int_M\tr(\Ric+\Hess f)\rho\dV=\cF.
\]
For any symmetric two-tensor $A$,
\[
\tau\left|A-\frac g{2\tau}\right|^2
=\tau|A|^2-\tr A+\frac n{4\tau}.
\]
Apply this identity to the two squares in \eqref{Fepsilon-monotonicity}, with weights $1$ and $\varepsilon^2/4$.
The preceding derivative is exactly \eqref{L0-W-monotonicity}.
\end{proof}

At $\varepsilon=0$, the corollary reads
\begin{align*}
\cW_0^0&=\tau\cF_0-P-\frac n4\bigl[\log(4\pi\tau)+2\bigr],\\
\frac d{dt}\cW_0^0
&=\tau\int_M\left|\Ric-\Hess\phi-\frac g{2\tau}\right|^2\rho\dV.
\end{align*}

This follows from Lott's identity \eqref{L0-Fzero-prime} by the remaining-time normalization \eqref{L0-W-definition}. The functional called $W$ in \cite[Section~4.2]{LiLiRF} is the unnormalized $\cF_0$.

At $\varepsilon=2$ and $\phi=h$, Corollary~\ref{cor-L0-Fheat} gives the conjugate heat equation, and
$f=-h-\tfrac n2\log(4\pi\tau)$.
The functional and its derivative become
\begin{align}
\cW_2^0&=\int_M\left[\tau(|\nabla f|^2+R)+f-n\right]\rho\dV,\notag\\
\frac d{dt}\cW_2^0
&=2\tau\int_M\left|\Ric+\Hess f-\frac g{2\tau}\right|^2\rho\dV.
\label{L0-W-Perelman}
\end{align}
These are Perelman's $W$-entropy and its monotonicity formula \cite{Perelman}.
Equality in \eqref{L0-W-monotonicity} at time $t$ requires a gradient shrinking Ricci soliton at that time. For $\varepsilon=0$, the condition is $\Ric-\Hess\phi=g/(2\tau)$, so the soliton potential is $-\phi$. For $\varepsilon>0$, the conditions are $\Ric+\Hess f=g/(2\tau)$ and $\phi-h$ spatially constant. Indeed, the difference of the two vanishing shifted tensors gives $\Hess(\phi-h)=0$, and a harmonic function on $M$ is constant. Conversely, these conditions make the corresponding squares vanish. The unnormalized functional $\mathcal F_\varepsilon$ has the steady equality conditions of Corollary~\ref{cor-F-rigidity}.

\subsection{\texorpdfstring{Log-Sobolev and entropy inequalities for $L_0$}{Log-Sobolev and entropy inequalities for L0}}\label{subsec-L0-inequalities}

We keep $\tau=T-t>0$ as in Section~\ref{subsec-L0-shrinking-W}. In this setting we prescribe $\phi-\varepsilon h/2$ from a reference bridge. The associated trial density evolves backward in $t$.

\begin{proposition}[The $L_0$ variational constant and log-Sobolev inequality]\label{prop-L0-log-sobolev}
Let $\varepsilon>0$ and fix a smooth solution $(\rho,\phi)$ of \eqref{RF-system} on $[t_0,t_1]$. Set $u=\sqrt{\widetilde\rho}$ for the trial density, so $u>0$ and $\int_Mu^2\dV=1$, and define
\begin{equation}\label{L0-mu-bridge}
\mu_\varepsilon^0(t)
:=\inf_{\substack{u\in C^\infty(M),\ u>0\\ \int_M u^2\dV=1}}
\cW_\varepsilon^0(t;u^2,\widetilde\phi),
\qquad
\widetilde\phi=\phi+\frac{\varepsilon}{2}\bigl(\log u^2-h\bigr).
\end{equation}
The prescribed $\phi-\varepsilon h/2$ includes its additive constant. The functional is evaluated at a fixed time on each trial pair. In terms of $u$, \eqref{L0-W-definition} becomes
\begin{align}
\cW_\varepsilon^0(t;u^2,\widetilde\phi)
={}&\frac{\varepsilon\tau}{2}\int_M\bigl(4|\nabla u|^2+Ru^2\bigr)\dV
-\frac{\varepsilon}{2}\int_Mu^2\log u^2\dV
\notag\\
&+\int_M\bigl[\tau(\partial_t-\Delta)-1\bigr]
\left(\phi-\frac{\varepsilon}{2}h\right)u^2\dV
-\frac n4\left(1+\frac{\varepsilon^2}{4}\right)
\bigl[\log(4\pi\tau)+2\bigr].
\label{L0-W-u-bridge}
\end{align}
Here $\partial_t$ acts on the prescribed combination, not on the trial function. The infimum is attained by a smooth positive function $u$ satisfying
\begin{equation}\label{L0-EL-bridge}
\begin{aligned}
&-2\varepsilon\tau\Delta u-\frac{\varepsilon}{2}u\log u^2
+\left\{\frac{\varepsilon\tau}{2}R+
\bigl[\tau(\partial_t-\Delta)-1\bigr]\left(\phi-\frac{\varepsilon}{2}h\right)\right\}u\\
&\qquad=\left\{\mu_\varepsilon^0(t)
+\frac n4\left(1+\frac{\varepsilon^2}{4}\right)
\bigl[\log(4\pi\tau)+2\bigr]\right\}u .
\end{aligned}
\end{equation}
The corresponding log-Sobolev inequality is
\begin{align}
\int_M u^2\log u^2\dV\le{}&
\tau\int_M\bigl(4|\nabla u|^2+Ru^2\bigr)\dV
+\frac{2}{\varepsilon}\int_M\bigl[\tau(\partial_t-\Delta)-1\bigr]
\left(\phi-\frac{\varepsilon}{2}h\right)u^2\dV
\notag\\
&-\frac{2}{\varepsilon}\left\{\mu_\varepsilon^0(t)
+\frac n4\left(1+\frac{\varepsilon^2}{4}\right)
\bigl[\log(4\pi\tau)+2\bigr]\right\}
\label{L0-log-sobolev-bridge}
\end{align}
for all $u\in H^1(M)$ with $\int_Mu^2\dV=1$, with equality at a minimizer. The function $\mu_\varepsilon^0(t)$ is nondecreasing in forward time.
\end{proposition}
\begin{proof}
The continuity equation gives $h_t=R-\Delta\phi-\langle\nabla h,\nabla\phi\rangle$. Subtract $\varepsilon/2$ times this identity from the Hamilton--Jacobi equation in \eqref{RF-system} to obtain
\begin{equation}\label{L0-fixed-combination-eq}
\left(\partial_t-\frac{\varepsilon}{2}\Delta\right)
\left(\phi-\frac{\varepsilon}{2}h\right)
+\frac12\left|\nabla\left(\phi-\frac{\varepsilon}{2}h\right)\right|^2
=\frac{(\varepsilon-2)^2}{8}R .
\end{equation}
The spatial identity \eqref{Fepsilon-square-form} also holds for a trial pair, by integration by parts in \eqref{Fepsilon-split}. Substitute
$\widetilde\phi-\log u^2=\phi-\varepsilon h/2+(\varepsilon/2-1)\log u^2$,
and integrate the mixed term by parts. By \eqref{L0-fixed-combination-eq}, the result is
\[
\cF_\varepsilon(u^2,\widetilde\phi)
=\frac{\varepsilon}{2}\int_M\bigl(4|\nabla u|^2+Ru^2\bigr)\dV
+\int_M(\partial_t-\Delta)\left(\phi-\frac{\varepsilon}{2}h\right)u^2\dV .
\]
Also,
$P=\frac{\varepsilon}{2}\int_Mu^2\log u^2\dV+\int_M(\phi-\varepsilon h/2)u^2\dV$
at the trial pair. These two expressions in \eqref{L0-W-definition} give \eqref{L0-W-u-bridge}.

After division by $\varepsilon/2>0$, the minimization in \eqref{L0-W-u-bridge} has the same form as in Proposition~\ref{prop-static-log-sobolev}: a positive Dirichlet coefficient, the negative entropy term, and a smooth potential. The same compactness, regularity and positivity argument gives a smooth positive minimizer. In the normalized variation, the entropy term contributes $-\frac{\varepsilon}{2}(\log u^2+1)u$ after dividing the first variation by two, and the Dirichlet term contributes $-2\varepsilon\tau\Delta u$. Absorb $-\varepsilon u/2$ into the mass multiplier. Testing against $u$ then identifies the multiplier on the right as the minimum in \eqref{L0-mu-bridge} plus the normalization term in \eqref{L0-EL-bridge}. Rearranging \eqref{L0-W-u-bridge} proves \eqref{L0-log-sobolev-bridge}.

To compare two times, start with a minimizing density at the later time and solve
\[
\partial_t\widetilde\rho
+\diver\left(\widetilde\rho\nabla\left(\phi-\frac{\varepsilon}{2}h\right)\right)
=-\frac{\varepsilon}{2}\Delta\widetilde\rho+R\widetilde\rho
\]
backward. In reverse time this is parabolic, and $\partial_t dV=-R\,dV$ ensures that probability mass is preserved. Together with \eqref{L0-fixed-combination-eq}, this gives \eqref{RF-system} for $(\widetilde\rho,\widetilde\phi)$. By \eqref{L0-W-monotonicity}, the earlier value of $\cW_\varepsilon^0$ is at most its later value. Taking the minimum at the earlier time proves the monotonicity of $\mu_\varepsilon^0$.
\end{proof}

At $\varepsilon=2$ and $\phi=h$, the prescribed combination vanishes. Then $\mu_2^0(t)=\mu(g(t),\tau)$ by \eqref{L0-W-Perelman}, and \eqref{L0-EL-bridge} and \eqref{L0-log-sobolev-bridge} reduce to Perelman's Euler--Lagrange equation and log-Sobolev inequality \cite{Perelman}.

\begin{proposition}[An entropy bound for $L_0$ bridges]\label{prop-L0-alpha-bridge}
Let $\varepsilon\ge0$. Suppose the class of smooth positive solutions of \eqref{RF-system} on $[t_0,t_1]$ is nonempty. Allow both endpoint densities to vary and define $\alpha_\varepsilon(t)$ as the infimum of $\cF_\varepsilon(t)$ over this class. Then $\alpha_\varepsilon(t)$ is finite and nondecreasing on $(t_0,t_1]$. Each bridge in the class satisfies
\begin{equation}\label{L0-entropy-lower-bridge}
H'(t)\ge\alpha_\varepsilon(t)
+\frac12\int_M\left[
|\nabla\phi|^2+R-\frac{\varepsilon^2}{4}\bigl(|\nabla h|^2+R\bigr)
\right]\rho\dV .
\end{equation}
In particular, for $t_0<s<t\le t_1$,
\begin{equation}\label{L0-entropy-increment-bridge}
H(t)-H(s)\ge
\int_s^t\left[\alpha_\varepsilon(r)
+\frac12\left(K(r)+S(r)-\frac{\varepsilon^2}{4}\cF(r)\right)\right]\dd r .
\end{equation}
These assertions require no curvature sign assumption.
\end{proposition}
\begin{proof}
Monotonicity follows from \eqref{Fepsilon-monotonicity}, since the infimum is over the same class at every time. For $\varepsilon>0$, \eqref{L0-fixed-combination-eq} implies that the positive function $e^{-(\phi-\varepsilon h/2)/\varepsilon}$ satisfies the forward heat equation with diffusivity $\varepsilon/2$ and potential $-(\varepsilon-2)^2R/(8\varepsilon)$. Normalize the integral of this function at $t_0$ to one. As in the proof of Proposition~\ref{prop-static-alpha-bridge}, the positive heat kernel bounds $(\partial_t-\Delta)(\phi-\varepsilon h/2)$ below uniformly over all bridges at each $t>t_0$. The identity
\[
\cF_\varepsilon
=\frac{\varepsilon}{2}\cF
+\int_M(\partial_t-\Delta)\left(\phi-\frac{\varepsilon}{2}h\right)\rho\dV
\]
then gives a uniform lower bound, since $\cF\ge-\sup_M|R|$.

For $\varepsilon=0$, take the trace in \eqref{L0-Fzero-prime} and apply Cauchy--Schwarz with $\rho\dV$ to get $\cF_0'\ge (H')^2/n$. Since $\cF_0=H'-(K+S)/2$, completion of the square yields
\[
\frac d{dt}\bigl[(t-t_0)^2\cF_0\bigr]
\ge \frac{(t-t_0)^2}{n}(H')^2+2(t-t_0)H'-(t-t_0)(K+S)
\ge -n-(t-t_0)(K+S).
\]
Along any comparison path $\gamma$, the Hamilton--Jacobi equation gives
\[
\frac d{ds}\phi(s,\gamma(s))
=\frac12\bigl(R+|\dot\gamma|^2\bigr)
-\frac12|\dot\gamma-\nabla\phi|^2 .
\]
Thus the characteristics of $\nabla\phi$ minimize the action with integrand $(R+|\dot\gamma|^2)/2$ between their endpoints. Compare on $[t_0,t]$ with constant-speed $g(t_0)$-geodesics. Uniform equivalence of the metrics, the diameter of $g(t_0)$, and the uniform bound on $R$ give
\[
\int_{t_0}^t(K+S)\,\dd s\le \frac{C}{t-t_0}+C(t-t_0),
\]
after averaging along the characteristics against the initial probability measure. Also $K+S\ge-\sup_{M\times[t_0,t_1]}|R|$. Apply $s-t_0\le t-t_0$ to the nonnegative quantity $K+S+\sup_{M\times[t_0,t_1]}|R|$. It follows that $\int_{t_0}^t(s-t_0)(K+S)\dd s\le C+C(t-t_0)^2$, with $C$ independent of the bridge. Integrating the differential inequality proves $\cF_0(t)\ge -n/(t-t_0)-C/(t-t_0)^2-C$.

Finally, \eqref{Fepsilon-entropy} and \eqref{RF-Pprime} give
$H'=\cF_\varepsilon+(K+S-\varepsilon^2\cF/4)/2$.
Using the infimum and integrating in time gives \eqref{L0-entropy-lower-bridge} and \eqref{L0-entropy-increment-bridge}.
\end{proof}

At $\varepsilon=0$, the inequalities have the form of the entropy bounds in \cite[Section~4.3]{LiLiRF}. Here the infimum is taken over solutions on a specified common interval. If one minimizes \eqref{Fepsilon-square-form} over unconstrained pairs at a single time with only the mass fixed, the infimum is $-\infty$: keep $\rho$ fixed and replace $\phi$ by large multiples of a nonconstant function.

\subsection{One-dimensional examples}\label{subsec-one-dimensional}

In dimension one, $\Ric=0$, so the Ricci flow is stationary. For the same bridge on a circle, the two entropy derivatives are
\[
\cF_\varepsilon'=H''
=\int_M\left(\phi_{xx}^2+\frac{\varepsilon^2}{4}h_{xx}^2\right)\rho\dd x,
\qquad
\cW'=-t\int_M\left[\left(\phi_{xx}-\frac1t\right)^2
+\frac{\varepsilon^2}{4}h_{xx}^2\right]\rho\dd x ,
\]
where $x$ is arc length. These follow from \eqref{static-Hsecond}, \eqref{Static-W} and \eqref{Fepsilon-monotonicity}. The shrinking derivative in \eqref{L0-W-monotonicity} is strictly positive on a circle: equality would require $\phi_{xx}=-1/(2\tau)$, contrary to periodicity.

\begin{example}[A cosine mode on the circle]
On the circle of length $2\pi$, set $\rho=(1+b(t)\cos x)/(2\pi)$ with $b(t)=b_0e^{-\varepsilon t/2}$ and $|b_0|<1$, and take $\phi=-\varepsilon h/2$. The bridge equations reduce to $\rho_t=(\varepsilon/2)\rho_{xx}$. Direct integration gives
\[
I=\frac{1}{2\pi}\int_0^{2\pi}\frac{b^2\sin^2 x}{1+b\cos x}\dd x
=1-\sqrt{1-b^2}.
\]
Indeed, the integrand is $1-b\cos x-(1-b^2)/(1+b\cos x)$, and the mean of $(1+b\cos x)^{-1}$ is $(1-b^2)^{-1/2}$. Using $H'=-\varepsilon I/2$ gives
\[
\cF_\varepsilon'=\frac{\varepsilon^2 b^2}{4\sqrt{1-b^2}},
\qquad
\cW'=-t\cF_\varepsilon'+\varepsilon(1-\sqrt{1-b^2})-\frac1t .
\]
In particular, the uniform density gives $\cF_\varepsilon'=0$ but $\cW'=-1/t$.
\end{example}

\begin{example}[Gaussian bridges on the line]
On $\mathbb R$ consider the centered Gaussian density with variance $s(t)>0$,
\[
\rho(t,x)=\frac{e^{-x^2/(2s(t))}}{\sqrt{2\pi s(t)}},
\qquad
\phi(t,x)=\frac{s'(t)}{4s(t)}x^2+C(t).
\]
The continuity equation holds. Comparing the quadratic and constant terms in the Hamilton--Jacobi equation gives $2ss''-(s')^2=-\varepsilon^2$ and $C'=\varepsilon^2/(4s)$. For instance, on $[0,T]$ the solution with variances $s_0,s_1>0$ at the endpoints is
\[
s(t)=(1-\theta)^2s_0+\theta^2s_1
+2\theta(1-\theta)\sqrt{s_0s_1+\varepsilon^2T^2/4},\qquad \theta=t/T .
\]
The Gaussian decay justifies the integrations by parts in the entropy formulas. Here $I=1/s$ and $\cN=\sqrt{2\pi e\,s}$, so
\[
\cN''=-\frac{\varepsilon^2}{4s^2}\cN,\qquad
\cF_\varepsilon'=\frac{(s')^2+\varepsilon^2}{4s^2},\qquad
\cW'=-t\left[\left(\frac{s'}{2s}-\frac1t\right)^2+\frac{\varepsilon^2}{4s^2}\right].
\]
For $\varepsilon>0$, this family attains the quantitative entropy-power bound on the line while both entropy derivatives have strict signs.
\end{example}

\medskip
\noindent\textbf{Acknowledgements.} The authors thank Dr. Songzi Li for helpful discussions. ChatGPT (OpenAI) was used to assist with drafting and editing the English text and checking mathematical derivations.

\bigskip

Yu-Zhao Wang

{\sc School of  Mathematics and Statistics, Shanxi University, Taiyuan, 030006, Shanxi, China}
\\ E-mail: {wangyuzhao@sxu.edu.cn}

\medskip
Xiang-Dong Li

{\sc State Key Laboratory of Mathematical Sciences, Academy of Mathematics and Systems Science, Chinese Academy of Sciences, No. 55, Zhongguancun East Road, Beijing, 100190, China,

and

 School of Mathematics, University of Chinese Academy of Sciences, Beijing, 100049, China}
\\ Email: xdli@amt.ac.cn


\begin{thebibliography}{99}

\bibitem{BB}
J.-D.~Benamou and Y.~Brenier,
A computational fluid mechanics solution to the Monge--Kantorovich mass transfer problem,
\emph{Numer. Math.} \textbf{84} (2000), 375--393.

\bibitem{CLN}
B.~Chow, P.~Lu, and L.~Ni, \emph{Hamilton's Ricci Flow}, Graduate Studies in Mathematics, vol.~77, American Mathematical Society, Providence, RI, 2006.

\bibitem{Conforti}
G.~Conforti,
A second order equation for Schr\"odinger bridges with applications to the hot gas experiment and entropic transportation cost,
\emph{Probab. Theory Related Fields} \textbf{174} (2019), 1--47.

\bibitem{FIN}
M.~Feldman, T.~Ilmanen and L.~Ni,
Entropy and reduced distance for Ricci expanders,
\emph{J. Geom. Anal.} \textbf{15} (2005), 49--62.

\bibitem{GLR}
I.~Gentil, C.~L\'eonard and L.~Ripani,
Dynamical aspects of the generalized Schr\"odinger problem via Otto calculus---a heuristic point of view,
\emph{Rev. Mat. Iberoam.} \textbf{36} (2020), 1071--1112.

\bibitem{GT}
N.~Gigli and L.~Tamanini,
Benamou--Brenier and duality formulas for the entropic cost on $\mathrm{RCD}^*(K,N)$ spaces,
\emph{Probab. Theory Related Fields} \textbf{176} (2020), 1--34.

\bibitem{Leonard}
C.~L\'eonard,
A survey of the Schr\"odinger problem and some of its connections with optimal transport,
\emph{Discrete Contin. Dyn. Syst.} \textbf{34} (2014), 1533--1574.

\bibitem{LeonardConvex}
C.~L\'eonard,
On the convexity of the entropy along entropic interpolations,
in N.~Gigli (ed.), \emph{Measure Theory in Non-Smooth Spaces},
Partial Differential Equations and Measure Theory, De Gruyter Open, 2017, pp.~195--242.

\bibitem{LiLiSurvey}
S.~Li and X.-D.~Li,
$W$-entropy formulas on super Ricci flows and Langevin deformation on Wasserstein space over Riemannian manifolds,
\emph{Sci. China Math.} \textbf{61} (2018), 1385--1406.

\bibitem{LiLi}
S.~Li and X.-D.~Li,
$W$-entropy and Langevin deformation on Wasserstein space over Riemannian manifolds,
\emph{Probab. Theory Related Fields} \textbf{188} (2024), 911--955.

\bibitem{LiLiPower}
S.~Li and X.-D.~Li,
On the Shannon entropy power on Riemannian manifolds and Ricci flow,
\emph{Tohoku Math. J. (2)} \textbf{76} (2024), 577--608.

\bibitem{LiLiRF}
S.~Li and X.-D.~Li,
$W$-entropy formula and Langevin deformation on the Wasserstein space over the Ricci flow,
\emph{Commun. Anal. Geom.}, to appear.

\bibitem{LiWitten}
X.-D.~Li,
Perelman's entropy formula for the Witten Laplacian on Riemannian manifolds via Bakry--\'Emery Ricci curvature,
\emph{Math. Ann.} \textbf{353} (2012), 403--437.

\bibitem{Lott}
J.~Lott,
Optimal transport and Perelman's reduced volume,
\emph{Calc. Var. Partial Differential Equations} \textbf{36} (2009), 49--84.

\bibitem{LV}
J.~Lott and C.~Villani,
Ricci curvature for metric-measure spaces via optimal transport,
\emph{Ann. of Math. (2)} \textbf{169} (2009), 903--991.

\bibitem{McCann}
R.~J.~McCann,
A convexity principle for interacting gases,
\emph{Adv. Math.} \textbf{128} (1997), 153--179.

\bibitem{MT}
R.~J.~McCann and P.~M.~Topping,
Ricci flow, entropy and optimal transportation,
\emph{Amer. J. Math.} \textbf{132} (2010), 711--730.

\bibitem{Ni}
L.~Ni,
The entropy formula for linear heat equation,
\emph{J. Geom. Anal.} \textbf{14} (2004), 87--100.

\bibitem{Otto}
F.~Otto,
The geometry of dissipative evolution equations: the porous medium equation,
\emph{Comm. Partial Differential Equations} \textbf{26} (2001), 101--174.

\bibitem{Perelman}
G.~Perelman,
The entropy formula for the Ricci flow and its geometric applications,
\href{https://arxiv.org/abs/math/0211159}{arXiv:math/0211159}, 2002.

\bibitem{Ripani}
L.~Ripani,
Convexity and regularity properties for entropic interpolations,
\emph{J. Funct. Anal.} \textbf{277} (2019), 368--391.

\bibitem{Sturm}
K.-T.~Sturm,
On the geometry of metric measure spaces. II,
\emph{Acta Math.} \textbf{196} (2006), 133--177.

\bibitem{Tamanini}
L.~Tamanini,
A generalization of Costa's entropy power inequality,
\emph{IEEE Trans. Inform. Theory} \textbf{68} (2022), 4224--4229.

\bibitem{Topping}
P.~M.~Topping,
$\mathcal L$-optimal transportation for Ricci flow,
\emph{J. Reine Angew. Math.} \textbf{636} (2009), 93--122.

\end{thebibliography}
\end{document}